\documentclass[12pt]{amsart}

\usepackage[
    left=0.75in,
    right=0.75in,
    top=1in,
    bottom=1in
]{geometry}
\usepackage{amssymb}
\usepackage{amsmath}
\usepackage{amsthm}
\usepackage{hyperref}
\usepackage[dvipsnames]{xcolor}
\usepackage[shortlabels]{enumitem}
\usepackage[normalem]{ulem}
\usepackage{cleveref}

\usepackage[title]{appendix}
\usepackage{tikz}
\usepackage{float}
\usetikzlibrary{shapes.geometric}

\newtheorem{thm}{Theorem}[section]
\newtheorem{lem}[thm]{Lemma}
\newtheorem{prop}[thm]{Proposition}
\newtheorem{cor}[thm]{Corollary}

\newtheorem{obs}[thm]{Observation}

\theoremstyle{definition}
\newtheorem{example}[thm]{Example}
\newtheorem{definition}[thm]{Definition}

\theoremstyle{plain}

\newcommand{\Cat}{\mathrm{Cat}}

\begin{document}
\bibliographystyle{plain}

\author{Sihong Pan and Jiayuan Wang}
\title{Full commutativity in complex reflection groups $G(m,m,n)$}
\date{}


\begin{abstract}
We characterize fully commutative elements of
$G(m,m,n)$ with respect to the Corran--Picantin
generating set for $m\ge3$ and $n\ge2$, both in
terms of canonical reduced expressions and directly
from their matrix entries.
We also characterize the permutations admitting
fully commutative lifts by four forbidden patterns
and determine the number of such lifts.
We obtain an explicit counting formula and a
generating function, and refine the enumeration
by Corran--Picantin length.
The total number of fully commutative elements
agrees with the count obtained by Feinberg,
Kim, Lee, and Oh, whose definition of full
commutativity uses an embedding into $G(m,1,n)$.
\end{abstract}

\maketitle

\section{Introduction}\label{sec:intro}

Let $(W,S)$ be a Coxeter system. An element of $W$ is
\emph{fully commutative} (FC) if any two of its reduced
expressions are related by interchanging adjacent commuting
generators. Stembridge developed the structural and
enumerative theory of these elements in
\cite{stembridge1996fully,stembridge1997some,stembridge1998enumeration}.
Independently, Fan studied the simply-laced case in his
Ph.D. thesis~\cite{fan1995hecke}.
Full commutativity admits several complementary descriptions,
including forbidden subwords, canonical reduced expressions,
and pattern avoidance.

In the symmetric group $S_n$, the fully commutative elements
are precisely the $321$-avoiding permutations
\cite{billeyJockuschStanley1993}, and their number is the
$n$th Catalan number. Stembridge obtained corresponding
characterizations in types $B_n$ and $D_n$
\cite{stembridge1997some}.
In type $D_n$, full commutativity is equivalent to avoiding
all signed patterns $(a,b,c)$ satisfying
\begin{equation*}
    |a|>b>c
    \qquad\text{or}\qquad
    -b>|a|>c.
\end{equation*}
In type $B_n$, one imposes the same restrictions on triples
and also excludes the pattern $(-1,-2)$.
Thus, in the classical types, full commutativity can be
recognized directly from permutation representations.

Finite complex reflection groups provide a natural setting
in which to extend this theory. For positive integers
$m,p,n$ with $p\mid m$, the group $G(m,p,n)$ consists of
the $n\times n$ monomial matrices whose nonzero entries
are $m$th roots of unity and whose product is an
$(m/p)$th root of unity.
The special cases $G(1,1,n)=S_n$, $G(2,1,n)$, and
$G(2,2,n)$ recover types $A_{n-1}$, $B_n$, and $D_n$,
respectively, in the usual rank ranges.
Gabriel Feinberg, Sungsoon Kim, Kyu-Hwan Lee, and
Se-jin Oh~\cite{FKLO} enumerated the fully commutative
elements of $G(m,1,n)$, recovering the classical type
$B_n$ count when $m=2$.
Wang~\cite{wang2023note} subsequently showed that an
element of $G(m,1,n)$ is fully commutative if and only
if replacing every nonzero entry different from $1$
by $-1$ produces a fully commutative signed permutation.
This gives a pattern-avoidance characterization and
relates the enumeration in $G(m,1,n)$ to the numbers
of fully commutative elements of $B_n$ with each
possible number of negative entries.

For $G(m,m,n)$, the choice of generators is essential.
Feinberg, Kim, Lee, and Oh define full commutativity
through a fixed embedding into $G(m,1,n)$
\cite[Definition~3.8]{FKLO}; their enumeration at $m=2$
differs from the classical type $D_n$ enumeration
\cite[Remark~5.4]{FKLO}.
Wang~\cite[Section~4.1]{wang2023note} discusses
difficulties with the classical generating set and
examines alternative affine and star generating sets.
In this paper, we study full commutativity with respect
to the Corran--Picantin (CP) generating set
\cite{corran2011new},
\begin{equation*}
    \mathcal S
    =
    \{t_a:a\in\mathbb Z/m\mathbb Z\}
    \cup\{s_2,\ldots,s_{n-1}\},
\end{equation*}
whose generators are defined in Section~\ref{sec:results}.
When $m=2$ and $n\ge4$, this is the standard Coxeter
generating set of type $D_n$.
Our characterization and enumeration concern
$m\ge3$ and $n\ge2$.

Our main result characterizes fully commutative elements
in terms of their canonical reduced expressions.
Write
\begin{equation*}
    \begin{aligned}
        A_{p,j}&=s_ps_{p+1}\cdots s_j
        &&(2\le p\le j\le n-1),\\
        T_{a,h}&=t_as_2s_3\cdots s_h
        &&(1\le h\le n-1,\ a\in\mathbb Z/m\mathbb Z),
    \end{aligned}
\end{equation*}
where $T_{a,1}=t_a$.
Theorem~\ref{thm:FC-characterization} states that
$g\in G(m,m,n)$ is fully commutative if and only if
its canonical reduced expression has the form
\begin{equation*}
    L(g)
    =
    A_{p_1,j_1}\cdots A_{p_r,j_r}
    T_{a_1,h_1}\cdots T_{a_k,h_k},
\end{equation*}
where $r,k\ge0$, either sequence of blocks may be empty,
the second indices of all blocks are strictly decreasing
from left to right, and
\begin{equation*}
    p_1>\cdots>p_r\ge2,
    \qquad
    a_i\ne a_{i+1}
    \quad (1\le i<k).
\end{equation*}

We also give an equivalent criterion directly in terms
of the matrix entries
(Corollary~\ref{cor:FC-forbidden-submatrices}).
An element $g\in G(m,m,n)$ is fully commutative if and
only if it contains no submatrix of either of the forms
\begin{equation*}
    \begin{bmatrix}
        \ast&0\\
        0&\beta
    \end{bmatrix}
    \qquad (\beta\notin \{0,1\}),
    \qquad\qquad
    \begin{bmatrix}
        0&0&\ast\\
        0&1&0\\
        \ast&0&0
    \end{bmatrix}.
\end{equation*}
Here each star denotes an arbitrary nonzero entry;
different stars may represent different values.
The selected rows and columns retain their original
order and need not be consecutive, and the selected
nonzero entries need not have product $1$.

Let
$\phi:G(m,m,n)\longrightarrow S_n$ be the map that
replaces every nonzero matrix entry by $1$.
On permutation matrices, CP full commutativity agrees
with full commutativity in type $A$, and hence with
$321$-avoidance.
However, $\phi(g)$ may contain $321$ even when $g$
is fully commutative.
An \emph{FC lift} of $\pi\in S_n$ is a fully
commutative element $g\in G(m,m,n)$ with $\phi(g)=\pi$.
Let $\mathcal P=\{1432,2431,4132,4231\}$, and let
$\operatorname{Av}_n(\mathcal P)$ denote the permutations
in $S_n$ that avoid every pattern in $\mathcal P$.
We prove that
\begin{equation*}
    \{\phi(g):g\in G(m,m,n),\ g\text{ is FC}\}
    =
    \operatorname{Av}_n(\mathcal P).
\end{equation*}
Bruner's enumeration of this avoidance class
\cite[Theorem~1]{Bruner2015} therefore gives the size of the above set as
\begin{equation*}
    \binom{2n-2}{n-1}.
\end{equation*}
Moreover, if $\pi\in\operatorname{Av}_n(\mathcal P)$
has $t$ left-to-right minima, then
\begin{equation*}
    \bigl|
        \{g\in G(m,m,n):\phi(g)=\pi,\ g\text{ is FC}\}
    \bigr|
    =
    \begin{cases}
        1, & t=1,\\
        m(m-1)^{t-2}, & t\ge2.
    \end{cases}
\end{equation*}
For even $m$, we also examine the projection from
$G(m,m,n)$ to $G(2,2,n)$ and give examples showing
that full commutativity need not be preserved or
reflected by this projection.

We obtain an explicit enumeration for arbitrary $m\ge3$
and $n\ge2$. Let $N_{m,n}$ denote the number of fully
commutative elements of $G(m,m,n)$ with respect to
$\mathcal S$. Theorem~\ref{thm:FC-enumeration} gives
\begin{equation*}
    N_{m,n}
    =
    \sum_{h=0}^{n-1}
    \frac{h+1}{n}
    \binom{2n-h-2}{n-1}m^h.
\end{equation*}
Writing
\begin{equation*}
    \Cat(z)=\sum_{r\ge0}\Cat_rz^r,
    \qquad
    \Cat_r=\frac{1}{r+1}\binom{2r}{r},
\end{equation*}
we also obtain
\begin{equation*}
    1+\sum_{n\ge2}N_{m,n}z^{n-1}
    =
    \frac{\Cat(z)}{1-mz\Cat(z)}
\end{equation*}
(Corollary~\ref{cor:FC-generating-function}).
For $m\ge3$ and $n\ge3$, these numbers agree with
those in \cite[Corollary~5.3 and Remark~5.5]{FKLO},
giving the same enumerative sequence an interpretation
in terms of the Corran--Picantin generating set.

Finally, we refine the enumeration by Corran--Picantin
length, denoted by $\ell_{\mathrm{CP}}$ and measured
with respect to $\mathcal S$
(Theorem~\ref{thm:FC-length-enumeration}).
For every fully commutative element $g$, we have
\begin{equation*}
    \ell_{\mathrm{CP}}(g)=\ell(\phi(g)),
\end{equation*}
where $\ell$ is the usual Coxeter length in $S_n$.
This identity, together with our enumeration of
FC lifts, gives an expression for the length
generating polynomial in terms of the inversion
number and the number of left-to-right minima
of permutations in $\operatorname{Av}_n(\mathcal P)$
(Corollary~\ref{cor:FC-length-permutation-statistics}).
The maximum CP length of a fully commutative element
is $\binom{n}{2}$, and
\begin{equation*}
    \left|
        \left\{
            g\in G(m,m,n):
            g\text{ is FC},\
            \ell_{\mathrm{CP}}(g)=\binom{n}{2}
        \right\}
    \right|
    =
    m(m-1)^{n-2}.
\end{equation*}

The paper is organized as follows.
Section~\ref{sec:results} presents the characterizations.
Section~\ref{sec:connections-types-A-D} discusses
FC lifts and the connections with types $A$ and $D$.
Section~\ref{sec:enumeration} gives the enumeration
and its refinement by length.
Section~\ref{sec:open} concludes with further questions.

\section{Characterization of fully commutative elements}\label{sec:results}

We study fully commutative elements of $G(m,m,n)$ with respect
to the Corran--Picantin generating set.
For $m\ge 3$, we characterize these elements in terms of
their canonical reduced expressions.

\begin{definition}
Let $m\ge 2$ and $n\ge 2$, and let $w$ be a primitive
$m$th root of unity.
The complex reflection group $G(m,m,n)$ consists of all
$n\times n$ monomial matrices whose nonzero entries are
$m$-th roots of unity and have product $1$.

For $i\in\mathbb Z/m\mathbb Z$, define
\begin{equation*}
    t_i=
    \begin{bmatrix}
        0 & w^{-i}\\
        w^i & 0
    \end{bmatrix}
    \oplus I_{n-2},
\end{equation*}
where the identity matrix $I_0$ is understood
to be empty when $n=2$. 

For $2\le j\le n-1$, let $s_j$ be the permutation matrix
corresponding to the adjacent transposition $(j,j+1)$.
The \emph{Corran--Picantin generating set} of $G(m,m,n)$ is
\begin{equation*}
    \mathcal S=
    \{t_i:i\in\mathbb Z/m\mathbb Z\}
    \cup
    \{s_2,\ldots,s_{n-1}\}.
\end{equation*}
We also write $s_1=t_0$.
Indices on the generators $t_i$ are understood modulo $m$.
\end{definition}

We record the defining relations in the Corran--Picantin
presentation
\cite[Theorem~2.1]{corran2011new}:
\begin{equation}\label{eq:CP-defining-relations}
    \begin{aligned}
        x^2&=1
        &&(x\in\mathcal S),\\
        s_i s_{i+1}s_i&=s_{i+1}s_i s_{i+1}
        &&(2\le i\le n-2),\\
        t_a s_2t_a&=s_2t_a s_2
        &&(a\in\mathbb Z/m\mathbb Z,\ n\ge3),\\
        s_i s_j&=s_j s_i
        &&(2\le i,j\le n-1,\ |i-j|>1),\\
        t_a s_j&=s_jt_a
        &&(a\in\mathbb Z/m\mathbb Z,\ 3\le j\le n-1),\\
        t_at_{a-1}&=t_bt_{b-1}
        &&(a,b\in\mathbb Z/m\mathbb Z).
    \end{aligned}
\end{equation}
The second and third lines are the two families
of braid relations of length three in this presentation.
When $n=2$, all relations involving $s$-generators
are omitted.

For distinct generators, with
$2\le i,j\le n-1$ and
$a,b\in\mathbb Z/m\mathbb Z$, the complete
commutation conditions are
\begin{equation}\label{eq:CP-commutation-criterion}
    \begin{aligned}
        s_i s_j=s_j s_i
        &\quad\Longleftrightarrow\quad |i-j|>1,\\
        t_a s_j=s_jt_a
        &\quad\Longleftrightarrow\quad j\ge3,\\
        t_at_b=t_bt_a
        &\quad\Longleftrightarrow\quad
        2(a-b)\equiv0\pmod m.
    \end{aligned}
\end{equation}
The last equivalence follows directly from
\begin{equation*}
    t_at_b
    =
    \operatorname{diag}
    \bigl(w^{b-a},w^{a-b},1,\ldots,1\bigr).
\end{equation*}

\begin{definition}
For $g\in G(m,m,n)$, its \emph{Corran--Picantin length} is
\begin{equation*}
    \ell_{\mathrm{CP}}(g)
    =
    \min\{
        k\in\mathbb Z_{\ge 0}:
        g=r_1\cdots r_k,\ 
        r_1,\ldots,r_k\in\mathcal S
    \}.
\end{equation*}
An expression $g=r_1\cdots r_k$ with each $r_i\in\mathcal S$
is \emph{reduced} if $k=\ell_{\mathrm{CP}}(g)$.
The empty word represents the identity and has length $0$.
\end{definition}



\begin{definition}
Two words over $\mathcal S$ are \emph{commutation equivalent}
if one can be obtained from the other by a sequence of
interchanges of adjacent commuting generators.
An element $g\in G(m,m,n)$ is \emph{fully commutative}
with respect to $\mathcal S$ if any two reduced expressions
for $g$ are commutation equivalent.
\end{definition}

\begin{example}\label{ex:CP-length-and-FC}
Let $m\ge3$ and $n\ge4$, and let $w$ be a
primitive $m$-th root of unity.

First, consider
\begin{equation*}
    g=t_0s_3=s_3t_0.
\end{equation*}
Since the underlying permutation of $g$ is
$(1,2)(3,4)$, it cannot be expressed using
one generator. Hence
\begin{equation*}
    \ell_{\mathrm{CP}}(g)=2,
\end{equation*}
and both displayed expressions are reduced.

Moreover, one can check that these are the only reduced expressions
for $g$.
Since $t_0$ and $s_3$ commute, the two reduced
expressions are commutation equivalent.
Thus $g$ is fully commutative.

Now consider
\begin{equation*}
    h=t_0t_1=t_1t_2
    =
    \operatorname{diag}(w,w^{-1},1,\ldots,1).
\end{equation*}
Since $h$ is a nonidentity diagonal matrix and
the underlying permutation of every CP generator
is a transposition, $h$ cannot be expressed using
fewer than two generators.
Thus
\begin{equation*}
    \ell_{\mathrm{CP}}(h)=2, 
\end{equation*}
and both $t_0t_1$ and $t_1t_2$ are reduced
expressions for $h$.

However, these expressions are not commutation
equivalent, since interchanging adjacent commuting
generators cannot change which generators occur
in a word. Therefore $h$ is not fully commutative.
\end{example}


To state our characterization of fully commutative elements,
we use canonical reduced expressions obtained from
Neaime's geodesic normal form \cite[Section~3.1]{Neaime}.
We first introduce notation for the blocks that occur
in these expressions.

\begin{definition}
Let $1\le j\le n-1$.
For $1\le p\le j$, define
\begin{equation*}
    \langle p^0,j]
    =
    s_p s_{p+1}\cdots s_j.
\end{equation*}
For $1\le a\le m-1$, define
\begin{equation*}
    \begin{aligned}
        \langle(-1)^a,j]
        &=
        t_a s_2s_3\cdots s_j,\\
        \langle0^a,j]
        &=
        t_0t_a s_2s_3\cdots s_j,\\
        \langle(-q)^a,j]
        &=
        s_qs_{q-1}\cdots s_2\,
        t_0t_a\,
        s_2s_3\cdots s_j
        \qquad (2\le q\le j).
    \end{aligned}
\end{equation*}
The string $s_2s_3\cdots s_j$ is understood to be empty
when $j=1$.
In the notation $\langle p^a,j]$, the symbols $p$ and $a$
are separate parameters.

Let $\varepsilon$ denote the empty word, and set
\begin{equation*}
        \mathcal B_j
        ={}
        \{\varepsilon\}
        \cup
        \{\langle p^0,j]:1\le p\le j\}
        {}\cup
        \{\langle p^a,j]:
          -j\le p\le 0,\ 1\le a\le m-1\}.
\end{equation*}
We call the words in $\mathcal B_j$ \emph{canonical blocks}.
\end{definition}



We now revisit the fully commutative element introduced
in Example~\ref{ex:CP-length-and-FC} to illustrate
how an element of $G(m,m,n)$ can be expressed as a
product of canonical blocks. In particular, some
of these blocks may be empty.

\begin{example}\label{ex:canonical-blocks}
Let $m=3$ and $n=4$, and recall the element
$g=t_0s_3$ from Example~\ref{ex:CP-length-and-FC}.
Since $t_0$ and $s_3$ commute, we have
\begin{equation*}
    g=s_3t_0
    =\langle3^0,3]\langle1^0,1].
\end{equation*}
Thus $g$ has the block expression
\begin{equation*}
    g=C_3C_2C_1,
\end{equation*}
where
\begin{equation*}
    C_3=\langle3^0,3]=s_3,\qquad
    C_2=\varepsilon,\qquad
    C_1=\langle1^0,1]=t_0.
\end{equation*}
In particular, $C_j\in\mathcal B_j$ for
$1\le j\le3$.
\end{example}

We now explain how the canonical blocks combine to give
a reduced expression for each element of $G(m,m,n)$.
The following proposition reformulates Neaime's geodesic
normal form \cite[Section~3]{Neaime} in our block notation.

\begin{prop}\label{prop:canonical-reduced-expression}
Every element $g\in G(m,m,n)$ has a unique block expression
\begin{equation*}
g=C_{n-1}C_{n-2}\cdots C_1,
\qquad
C_j\in\mathcal B_j
\text{ for }1\le j\le n-1,
\end{equation*}
and the corresponding word is reduced.
\end{prop}

\begin{proof}
Apply Neaime's algorithm to $g^{-1}$.  It produces a
uniquely determined geodesic normal form
\begin{equation*}
\operatorname{RE}(g^{-1})
=
\operatorname{RE}_2(g^{-1})
\operatorname{RE}_3(g^{-1})
\cdots
\operatorname{RE}_n(g^{-1}).
\end{equation*}
After replacing Neaime's generator $s_{j+1}$ by our $s_j$
and reversing the word, each factor
$\operatorname{RE}_{j+1}(g^{-1})$ gives a block
$C_j\in\mathcal B_j$.
Since every generator in the Corran--Picantin generating
set is an involution, the reversed word represents $g$.
Moreover, the reversal of a reduced expression is again
reduced.

It remains to prove uniqueness.
By the definition of the canonical blocks, we have
\begin{equation*}
    |\mathcal B_j|
    =1+j+(j+1)(m-1)
    =m(j+1).
\end{equation*}
Thus the number of possible tuples
$(C_{n-1},\ldots,C_1)$ is
\begin{equation*}
    \prod_{j=1}^{n-1}|\mathcal B_j|
    =m^{n-1}n!
    =|G(m,m,n)|.
\end{equation*}
Since every element of $G(m,m,n)$ is represented
by at least one such tuple, each element is
represented by exactly one.
\end{proof}

We now give this reduced expression a name. 

\begin{definition}
For $g\in G(m,m,n)$, the word
\begin{equation*}
    L(g)=C_{n-1}C_{n-2}\cdots C_1
\end{equation*}
given by Proposition~\ref{prop:canonical-reduced-expression}
is called the \emph{canonical reduced expression} of $g$.

After omitting the empty blocks, we write
\begin{equation*}
    L(g)
    =
    \langle p_1^{a_1},j_1]
    \langle p_2^{a_2},j_2]
    \cdots
    \langle p_r^{a_r},j_r],
    \qquad
    n>j_1>j_2>\cdots>j_r\ge1.
\end{equation*}
For the identity element, we take $r=0$.
\end{definition}

The following example, adapted from
\cite[Example~3.2]{Neaime}, illustrates the canonical reduced
expression in our notation.

\begin{example}
Let $w$ be a primitive third root of unity and let
\begin{equation*}
    g=
    \begin{bmatrix}
        0&0&0&1\\
        0&w&0&0\\
        0&0&w^2&0\\
        1&0&0&0
    \end{bmatrix}
    \in G(3,3,4).
\end{equation*}
Then
\begin{equation*}
    g=h^{-1},
    \ \text{where} \
    h=
    \begin{bmatrix}
        0&0&0&1\\
        0&w^2&0&0\\
        0&0&w&0\\
        1&0&0&0
    \end{bmatrix}.
\end{equation*}
In \cite[Example~3.2]{Neaime}, Neaime's algorithm gives
\begin{equation*}
    \operatorname{RE}(h)
    =
    t_0s_2t_1t_0s_3s_2t_0.
\end{equation*}
Therefore, reversing this expression gives
\begin{equation*}
        L(g)
        =
        t_0s_2s_3\,t_0t_1s_2\,t_0
        =
        \langle1^0,3]
        \langle0^1,2]
        \langle1^0,1].
\end{equation*}
One may verify directly that the product of the generators
in the expression above is equal to $g$.
\end{example}

Having fixed a canonical reduced expression for each element
of $G(m,m,n)$, we now determine which canonical expressions
represent fully commutative elements.
The key point is that full commutativity imposes strong local
restrictions on the subwords that may occur in a reduced
expression.
We begin with several elementary obstructions that will be
used repeatedly in the proof of the main characterization.

\begin{lem}\label{lem:braid-obstruction}
Let $m\ge3$ and let $g\in G(m,m,n)$.
If some reduced expression of $g$ contains a consecutive subword of one
of the following forms:
\begin{equation*}
    t_i s_2 t_i
    \qquad\text{or}\qquad
    s_j s_{j+1}s_j
    \quad (2\le j\le n-2),
\end{equation*}
then $g$ is not fully commutative.
\end{lem}

\begin{proof}
The defining relations give
\begin{equation*}
    t_i s_2 t_i=s_2t_i s_2
\quad
\text{and}
\quad
    s_j s_{j+1}s_j
    =
    s_{j+1}s_js_{j+1}.
\end{equation*}
Replacing either displayed subword by the other side of the
corresponding relation produces another reduced expression
for the same element.
Each replacement changes the number of occurrences
of at least one generator.
Since interchanges of adjacent commuting generators
preserve the number of occurrences of each generator,
the two reduced expressions are not commutation
equivalent.
Hence $g$ is not fully commutative.
\end{proof}

\begin{lem}\label{lem:t-pair-obstruction}
Let $m\ge3$ and let $g\in G(m,m,n)$.
If some reduced expression of $g$ contains a consecutive subword
$t_it_j$, then $g$ is not fully commutative.
\end{lem}

\begin{proof}
Since the expression is reduced, we have $i\ne j$.
Moreover,
\begin{equation*}
    t_it_j
    =
    \operatorname{diag}
    \left(
        w^{j-i},
        w^{i-j},
        1,\ldots,1
    \right).
\end{equation*}
Thus, whenever
\begin{equation*}
    \ell-k\equiv j-i\pmod m,
\end{equation*}
we have
\begin{equation*}
    t_it_j=t_kt_\ell.
\end{equation*}

Since $m\ge3$, we may choose
$k\in\mathbb Z/m\mathbb Z$ with $k\notin\{i,j\}$.
Set
\begin{equation*}
    \ell=k+j-i
    \qquad\text{in }\mathbb Z/m\mathbb Z.
\end{equation*}
Then $t_it_j=t_kt_\ell$.

Replacing the given occurrence of $t_it_j$ by
$t_kt_\ell$ produces another expression for $g$
of the same length, which is therefore reduced.
The new expression contains more occurrences of
$t_k$ than the original one.

Since interchanges of adjacent commuting generators
preserve the number of occurrences of each generator,
these two reduced expressions are not commutation
equivalent.
Hence $g$ is not fully commutative.
\end{proof}

The preceding lemmas immediately restrict the types of
canonical blocks that may occur in a fully commutative
element.  In particular, every canonical block containing
two consecutive $t$-generators is excluded.

\begin{cor}\label{cor:fc-block-types}
Let $m\ge3$ and let $g\in G(m,m,n)$ be fully commutative.
Then every nonempty block in $L(g)$ is of one of the
following two forms:
\begin{equation*}
    s_p s_{p+1}\cdots s_j
    \quad (2\le p\le j),
\qquad
\text{or}
\qquad
    t_a s_2s_3\cdots s_j
    \quad
    (a\in\mathbb Z/m\mathbb Z).
\end{equation*}
\end{cor}

\begin{proof}
By the definition of the canonical blocks, the only possibilities are
\begin{equation*}
    \langle p^0,j],
    \qquad
    \langle(-1)^a,j],
    \qquad
    \langle0^a,j],
    \qquad
    \langle(-q)^a,j].
\end{equation*}
Lemma~\ref{lem:t-pair-obstruction} excludes the last
two types, since both contain the consecutive
subword $t_0t_a$.

Since $s_1=t_0$, the remaining blocks are precisely
\begin{equation*}
    s_p s_{p+1}\cdots s_j
    \quad (2\le p\le j),
\qquad
\text{and}
\qquad
    t_a s_2s_3\cdots s_j
    \quad
    (a\in\mathbb Z/m\mathbb Z).
    \qedhere
\end{equation*}
\end{proof}

For convenience, we introduce notation for these two types
of blocks.

\begin{definition}
For $2\le p\le j\le n-1$, define
\begin{equation*}
    A_{p,j}
    =
    s_p s_{p+1}\cdots s_j.
\end{equation*}
For $a\in\mathbb Z/m\mathbb Z$ and $1\le j\le n-1$, define
\begin{equation*}
    T_{a,j}
    =
    t_a s_2s_3\cdots s_j,
\end{equation*}
where the product $s_2s_3\cdots s_j$ is empty when $j=1$.
We refer to these as $A$-blocks and $T$-blocks,
respectively.
\end{definition}

We record the following observation on the actions of
$A$-blocks and $T$-blocks by left multiplication,
which will be useful in analyzing canonical reduced
expressions.

\begin{obs}\label{obs:canonical-block-row-action}
Let $M$ be an $n\times n$ matrix, and denote its
$i$th row by $R_i$.

For $2\le p\le j\le n-1$, let
$M'=A_{p,j}M$, and denote its $i$th row by $R'_i$.
Then
\begin{equation*}
    \begin{aligned}
        R'_p &= R_{j+1},\\
        R'_i &= R_{i-1}
        \qquad (p+1\le i\le j+1),
    \end{aligned}
\end{equation*}
while all other rows remain unchanged.

For $a\in\mathbb Z/m\mathbb Z$ and $1\le j\le n-1$,
let $M'=T_{a,j}M$, and denote its $i$th row by $R'_i$.
Then
\begin{equation*}
    \begin{aligned}
        R'_1 &= w^{-a}R_{j+1},\\
        R'_2 &= w^aR_1,\\
        R'_i &= R_{i-1}
        \qquad (3\le i\le j+1),
    \end{aligned}
\end{equation*}
while all other rows remain unchanged.
\end{obs} 

The preceding observation allows us to determine the
positions and values of the nonzero entries in a product
of $T$-blocks.

For $g\in G(m,m,n)$ and $i\in[n]$, let $c_i(g)$
denote the column index of the unique nonzero entry
in row $i$ of $g$, and define
\begin{equation*}
    \alpha_i(g)=g_{i,c_i}.
\end{equation*}
When $g$ is clear from the context, we simply write
$c_i$ and $\alpha_i$.

\begin{lem}\label{lem:T-block-row-structure}
Let
\begin{equation*}
    U=T_{a_1,h_1}\cdots T_{a_k,h_k}\in G(m,m,n),
\end{equation*}
where $1\le k\le n-1$,
$n-1\ge h_1>\cdots>h_k\ge1$, and
$a_i\ne a_{i+1}$ for $1\le i<k$.
Then
\begin{equation*}
    \begin{aligned}
        (c_1(U),\alpha_1(U))
        &=(h_1+1,w^{-a_1}),\\
        (c_i(U),\alpha_i(U))
        &=(h_i+1,w^{a_{i-1}-a_i})
        \qquad (2\le i\le k),\\
        (c_{k+1}(U),\alpha_{k+1}(U))
        &=(1,w^{a_k}).
    \end{aligned}
\end{equation*}
For $k+2\le i\le n$, we have
\begin{equation*}
    \alpha_i(U)=1,
\end{equation*}
and the column indices
$c_{k+2}(U),\ldots,c_n(U)$ are strictly increasing.
In particular,
\begin{equation*}
    c_1(U)>c_2(U)>\cdots>c_{k+1}(U),
\end{equation*}
and $\alpha_i(U)\ne1$ for $2\le i\le k$.

When $k=n-1$, the first $k+1$ rows account for
all $n$ rows, and in particular
\begin{equation*}
    (c_n(U),\alpha_n(U))
    =(1,w^{a_{n-1}}).
\end{equation*}
\end{lem}

\begin{proof}
We proceed by induction on $k$.

For $k=1$, we have $U=T_{a_1,h_1}$.
By Observation~\ref{obs:canonical-block-row-action},
\begin{equation*}
    \begin{aligned}
        (c_1(U),\alpha_1(U))
        &=(h_1+1,w^{-a_1}),\\
        (c_2(U),\alpha_2(U))
        &=(1,w^{a_1}).
    \end{aligned}
\end{equation*}
Moreover, the nonzero entries in rows
$3,\ldots,h_1+1$ occur in columns
$2,\ldots,h_1$, respectively, while
each row $i\ge h_1+2$ has its nonzero entry
in column $i$.
All these entries have value $1$, and their
column indices are strictly increasing.
Thus the result holds for $k=1$.

Now suppose $k\ge2$, and assume that the result
holds for products of $k-1$ $T$-blocks.
Write
\begin{equation*}
    U=T_{a_1,h_1}V,
    \qquad
    V=T_{a_2,h_2}\cdots T_{a_k,h_k}.
\end{equation*}
Since $h_1>h_2$, every factor of $V$ fixes
row $h_1+1$. Hence
\begin{equation*}
    (c_{h_1+1}(V),\alpha_{h_1+1}(V))
    =(h_1+1,1).
\end{equation*}

By Observation~\ref{obs:canonical-block-row-action},
the first row of $U$ is $w^{-a_1}$ times
row $h_1+1$ of $V$. Therefore,
\begin{equation*}
    (c_1(U),\alpha_1(U))
    =(h_1+1,w^{-a_1}).
\end{equation*}

The second row of $U$ is $w^{a_1}$
times the first row of $V$.
By the induction hypothesis,
\begin{equation*}
    (c_1(V),\alpha_1(V))
    =(h_2+1,w^{-a_2}).
\end{equation*}
Consequently,
\begin{equation*}
    (c_2(U),\alpha_2(U))
    =(h_2+1,w^{a_1-a_2}).
\end{equation*}

For $3\le i\le k+1$, row $i$ of $U$
is row $i-1$ of $V$.
Applying the induction hypothesis again,
we obtain
\begin{equation*}
    \begin{aligned}
        (c_i(U),\alpha_i(U))
        &=(h_i+1,w^{a_{i-1}-a_i})
        \qquad (3\le i\le k),\\
        (c_{k+1}(U),\alpha_{k+1}(U))
        &=(1,w^{a_k}).
    \end{aligned}
\end{equation*}
This establishes the asserted formulas
for the first $k+1$ rows.

It remains to consider rows $k+2,\ldots,n$.
Since $h_1>\cdots>h_k\ge1$, we have
$h_1\ge k$.
By Observation~\ref{obs:canonical-block-row-action},
these rows of $U$ are obtained, in order,
from rows
\begin{equation*}
    k+1,\ldots,h_1,\,
    h_1+2,\ldots,n
\end{equation*}
of $V$, with empty index ranges omitted.
In other words, they are obtained from
rows $k+1,\ldots,n$ of $V$ by deleting
row $h_1+1$.

By the induction hypothesis, the nonzero
entries in rows $k+1,\ldots,n$ of $V$
all have value $1$, and their column indices
are strictly increasing.
Deleting one row preserves both properties.
Hence
\begin{equation*}
    \alpha_i(U)=1
    \qquad (k+2\le i\le n),
\end{equation*}
and the corresponding column indices are
strictly increasing.
When $k=n-1$, there are no such remaining rows,
so this assertion is vacuous.

Finally, the inequalities
$h_1>\cdots>h_k\ge1$ give
\begin{equation*}
    c_1(U)>c_2(U)>\cdots>c_{k+1}(U).
\end{equation*}
Since $w$ is a primitive $m$th root of unity
and $a_{i-1}\ne a_i$, we also have
\begin{equation*}
    \alpha_i(U)=w^{a_{i-1}-a_i}\ne1
    \qquad (2\le i\le k).
\end{equation*}
This completes the induction.
\end{proof}

The following example illustrates the row structure of a product of $T$-blocks.

\begin{example}\label{ex:T-blocks}
Let $w$ be a primitive third root of unity, and consider
\begin{equation*}
    U=T_{1,3}T_{2,1}
    =
    \begin{bmatrix}
        0&0&0&w^2&0&0\\
        0&w^2&0&0&0&0\\
        w^2&0&0&0&0&0\\
        0&0&1&0&0&0\\
        0&0&0&0&1&0\\
        0&0&0&0&0&1
    \end{bmatrix}
    \in G(3,3,6).
\end{equation*}
The first three rows satisfy
\begin{equation*}
    \begin{aligned}
        (c_1(U),\alpha_1(U))&=(4,w^2),\\
        (c_2(U),\alpha_2(U))&=(2,w^2),\\
        (c_3(U),\alpha_3(U))&=(1,w^2).
    \end{aligned}
\end{equation*}
In particular,
\begin{equation*}
    c_1(U)>c_2(U)>c_3(U),
    \qquad
    \alpha_2(U)\ne1.
\end{equation*}
The remaining rows have nonzero entries equal to $1$,
with column indices
\begin{equation*}
    c_4(U)=3<c_5(U)=5<c_6(U)=6.
\end{equation*}
\end{example}

The next restriction concerns the relative positions of
$A$-blocks and $T$-blocks in the canonical reduced expression.
Although both types may occur, full commutativity forces all
$A$-blocks to precede all $T$-blocks.

\begin{lem}\label{lem:A-before-T}
Let $m\ge3$ and let $g\in G(m,m,n)$ be fully commutative.
Then no $T$-block in $L(g)$ can precede an $A$-block.
Consequently, the canonical reduced expression of $g$ has
the form
\begin{equation*}
    L(g)
    =
    A_{p_1,j_1}\cdots A_{p_r,j_r}
    T_{a_1,h_1}\cdots T_{a_k,h_k},
\end{equation*}
where either sequence of blocks may be empty.
\end{lem}

\begin{proof}
Suppose, to the contrary, that a $T$-block precedes an
$A$-block in $L(g)$. Then there are two consecutive blocks
of the form
\begin{equation*}
    T_{a,h}A_{p,j}
    =
    t_a s_2s_3\cdots s_h\,
    s_ps_{p+1}\cdots s_j,
\quad
\text{with}
\quad
    h>j\ge p\ge2.
\end{equation*}

If $h=p+1$, then necessarily $j=p$, and the displayed word
already contains the subword
\begin{equation*}
    s_ps_{p+1}s_p.
\end{equation*}

Now suppose $h\ge p+2$.
The first letter $s_p$ of the $A$-block commutes with
$s_{p+2},s_{p+3},\ldots,s_h$.
Hence, using only commutation relations, we may move this
$s_p$ to the left until the expression contains
\begin{equation*}
    s_ps_{p+1}s_p.
\end{equation*}

In either case, Lemma~\ref{lem:braid-obstruction} implies
that $g$ is not fully commutative, a contradiction.
Therefore no $T$-block can precede an $A$-block.
\end{proof}

We now describe how the $A$-blocks affect the rows
of a product of $T$-blocks.

\begin{lem}\label{lem:AT-block-row-structure}
Let $g\in G(m,m,n)$ have canonical reduced expression
\begin{equation*}
    L(g)=
    A_{p_1,j_1}\cdots A_{p_r,j_r}
    T_{a_1,h_1}\cdots T_{a_k,h_k},
\end{equation*}
where the second indices of all blocks are strictly
decreasing and
\begin{equation*}
    p_1>p_2>\cdots>p_r\ge2.
\end{equation*}
Let
\begin{equation*}
    U=T_{a_1,h_1}\cdots T_{a_k,h_k},
\end{equation*}
where $U=I_n$ if $k=0$, and set
$P=\{p_1,\ldots,p_r\}$.

Then, for every $1\le i\le r$,
\begin{equation*}
    c_{p_i}(g)=j_i+1,
    \qquad
    \alpha_{p_i}(g)=1.
\end{equation*}
In particular, the column indices of the nonzero
entries in rows indexed by $P$ are strictly increasing
from top to bottom.

Moreover, the remaining rows of $g$ are precisely
the rows of $U$ with indices
$j_1+1,\ldots,j_r+1$ removed, preserving
their relative order. In particular, the first
row of $g$ coincides with the first row of $U$.
\end{lem}

\begin{proof}
We apply the $A$-blocks from right to left.
Since all blocks to the right of $A_{p_i,j_i}$
have second indices smaller than $j_i$,
they fix row $j_i+1$.
Thus, by Observation~\ref{obs:canonical-block-row-action},
$A_{p_i,j_i}$ moves a row whose unique nonzero
entry is $1$ in column $j_i+1$ to position $p_i$.

Since $p_1>\cdots>p_r$, all subsequent
$A$-blocks have initial indices greater than
$p_i$, so this row remains in position $p_i$.
Consequently,
\begin{equation*}
    c_{p_i}(g)=j_i+1,
    \qquad
    \alpha_{p_i}(g)=1.
\end{equation*}
The strict inequalities among the $p_i$ and
$j_i$ show that these column indices are
strictly increasing from top to bottom.

Finally, each $A$-block moves one row to an
earlier position without changing the relative
order of the other rows.
Hence, after removing the rows indexed by $P$,
the remaining rows appear in the same order
as in $U$.
Since $p_i\ge2$ for every $i$, the first row
is unchanged.
\end{proof}

The following example illustrates the effect of
$A$-blocks on a product of $T$-blocks.

\begin{example}
Let $w$ be a primitive third root of unity, and consider
$g\in G(3,3,6)$ with canonical reduced expression
\begin{equation*}
    L(g)=A_{4,5}A_{2,4}T_{1,3}T_{2,1}.
\end{equation*}
Set $U=T_{1,3}T_{2,1}$. Then by Example~\ref{ex:T-blocks}
\begin{equation*}
    U=
    \begin{bmatrix}
        0&0&0&w^2&0&0\\
        0&w^2&0&0&0&0\\
        w^2&0&0&0&0&0\\
        0&0&1&0&0&0\\
        0&0&0&0&1&0\\
        0&0&0&0&0&1
    \end{bmatrix}.
\end{equation*}
Applying $A_{2,4}$ and then $A_{4,5}$ moves
rows $5$ and $6$ of $U$ to positions $2$ and $4$,
respectively. Thus
\begin{equation*}
    g=
    \begin{bmatrix}
        0&0&0&w^2&0&0\\
        0&0&0&0&1&0\\
        0&w^2&0&0&0&0\\
        0&0&0&0&0&1\\
        w^2&0&0&0&0&0\\
        0&0&1&0&0&0
    \end{bmatrix}.
\end{equation*}
In this case, $P=\{2,4\}$, and
\begin{equation*}
    \begin{aligned}
        (c_2(g),\alpha_2(g))&=(5,1),\\
        (c_4(g),\alpha_4(g))&=(6,1).
    \end{aligned}
\end{equation*}
The remaining rows of $g$ are rows $1,2,3,4$
of $U$, in the same relative order. One may verify directly from the definitions of the
$A$-blocks and $T$-blocks that their product is
indeed the displayed matrix $g$.
\end{example}

We next determine the relative positions of the initial
indices of the $A$-blocks.

\begin{lem}\label{lem:A-block-order}
Let $m\ge3$ and let $g\in G(m,m,n)$ be fully commutative.
Suppose that two consecutive $A$-blocks in $L(g)$ are
\begin{equation*}
    A_{p,h}A_{q,j},
\end{equation*}
where $h>j$. Then
\begin{equation*}
    p>q.
\end{equation*}
\end{lem}

\begin{proof}
Suppose, to the contrary, that $p\le q$.
Since
\begin{equation*}
    h>j\ge q,
\end{equation*}
we have $h\ge q+1$. Hence
\begin{equation*}
    A_{p,h}A_{q,j}
    =
    s_p\cdots s_qs_{q+1}\cdots s_h\,
    s_qs_{q+1}\cdots s_j.
\end{equation*}
The first letter $s_q$ of the second block commutes with
$s_{q+2},s_{q+3},\ldots,s_h$.
Thus, using only commutation relations, we may move this
$s_q$ to the left until the expression contains the subword
\begin{equation*}
    s_qs_{q+1}s_q.
\end{equation*}
By Lemma~\ref{lem:braid-obstruction}, this contradicts the
full commutativity of $g$.
Therefore $p>q$. 
\end{proof}

It remains to determine the restriction on consecutive
$T$-blocks.  In this case, full commutativity is controlled
by the indices of the initial $t$-generators.

\begin{lem}\label{lem:T-block-indices}
Let $m\ge3$ and let $g\in G(m,m,n)$ be fully commutative.
Suppose that two consecutive $T$-blocks in $L(g)$ are
\begin{equation*}
    T_{a,h}T_{b,j},
\end{equation*}
where $h>j$. Then
\begin{equation*}
    a\ne b.
\end{equation*}
\end{lem}

\begin{proof}
Suppose, to the contrary, that $a=b$. Then
\begin{equation*}
    T_{a,h}T_{a,j}
    =
    t_as_2s_3\cdots s_h\,
    t_as_2s_3\cdots s_j.
\end{equation*}
Since $h>j\ge1$, we have $h\ge2$.
The second occurrence of $t_a$ commutes with
$s_3,s_4,\ldots,s_h$.
Hence, using only commutation relations, we may move it to
the left until the expression contains the subword
\begin{equation*}
    t_as_2t_a.
\end{equation*}
By Lemma~\ref{lem:braid-obstruction}, this contradicts the
full commutativity of $g$.
Therefore $a\ne b$.
\end{proof}


The preceding results establish necessary conditions for
an element of $G(m,m,n)$ to be fully commutative.
We will show that these conditions are also sufficient.
To this end, we need to determine which generators can
occur as the first letter of a reduced expression.
The following lemma is a reformulation of
\cite[Proposition~3.13]{Neaime} in our notation. 


Recall the left descent set
\begin{equation*}
    D_L(g)=
    \{x\in\mathcal S:
      \ell_{\mathrm{CP}}(xg)=\ell_{\mathrm{CP}}(g)-1\}.
\end{equation*}

\begin{lem}\label{lem:left-descent-criterion}
Let $g\in G(m,m,n)$. For each $i\in[n]$, let $c_i$ be the column index of
the unique nonzero entry in row $i$ of $g$, and write
$\alpha_i=g_{i,c_i}$. Let $D_L(g)$ be defined above. 
Then the following hold.

For $2\le j\le n-1$, we have $s_j\in D_L(g)$ if and only if
either
\begin{equation*}
    c_j<c_{j+1}\quad\text{and}\quad\alpha_{j+1}\ne1,
\end{equation*}
or
\begin{equation*}
    c_j>c_{j+1}\quad\text{and}\quad\alpha_j=1.
\end{equation*}

For $a\in\mathbb Z/m\mathbb Z$, we have $t_a\in D_L(g)$
if and only if either
\begin{equation*}
    c_1<c_2\quad\text{and}\quad\alpha_2\ne1,
\end{equation*}
or
\begin{equation*}
    c_1>c_2\quad\text{and}\quad\alpha_1=w^{-a}.
\end{equation*}
\end{lem}

The following lemma determines the left descent set
directly from the canonical blocks.

\begin{lem}\label{lem:canonical-left-descents}
Let $m\ge3$ and let $g\in G(m,m,n)$ have canonical
reduced expression
\begin{equation*}
    L(g)=
    A_{p_1,j_1}\cdots A_{p_r,j_r}
    T_{a_1,h_1}\cdots T_{a_k,h_k},
\end{equation*}
where the second indices of all blocks are strictly
decreasing,
\begin{equation*}
    p_1>p_2>\cdots>p_r\ge2,
\end{equation*}
and $a_i\ne a_{i+1}$ for $1\le i<k$.
Let $P=\{p_1,\ldots,p_r\}$.

Then
\begin{equation*}
    D_L(g)\cap\{s_2,\ldots,s_{n-1}\}
    =
    \{s_i:i\in P,\ i+1\notin P\}.
\end{equation*}
Moreover, if $k>0$ and $2\notin P$, then
\begin{equation*}
    D_L(g)\cap\{t_a:a\in\mathbb Z/m\mathbb Z\}
    =
    \{t_{a_1}\}.
\end{equation*}
Otherwise, $D_L(g)$ contains no $t$-generator.
\end{lem}

\begin{proof}
Let
\begin{equation*}
    U=T_{a_1,h_1}\cdots T_{a_k,h_k}.
\end{equation*}


By Lemma~\ref{lem:T-block-row-structure},
we know the positions and values of the nonzero
entries of $U$.


By Lemma~\ref{lem:AT-block-row-structure},
the rows indexed by $P$ satisfy
\begin{equation*}
    c_{p_i}(g)=j_i+1,
    \qquad
    \alpha_{p_i}(g)=1.
\end{equation*}
Their column indices are strictly increasing
from top to bottom. Moreover, the remaining
rows of $g$ come from $U$, preserving their
relative order, and the first row of $g$
coincides with the first row of $U$.

We first determine the left descents among
the $s$-generators.

Now let $2\le p\le n-1$. In order to prove the first equality in the statement, we will show $s_p\in D_{L}(g)\Leftrightarrow p\in P \text{ and } p+1\notin P$. 

{\framebox{Necessity: ($s_p\in D_{L}(g)\Rightarrow p\in P \text{ and } p+1\notin P$)}} We prove the forward implication by contraposition.
Suppose that $p\notin P$ or $p+1\in P$. 
First assume that $p+1\in P$.
We claim that $s_p\notin D_L(g)$.

If $p\in P$, then rows $p$ and $p+1$ are both
inserted by $A$-blocks. Hence
\begin{equation*}
    c_p(g) < c_{p+1}(g),\quad \text{and} \quad \alpha_p(g)=\alpha_{p+1}(g)=1.
\end{equation*}

If $p\notin P$, then row $p+1$ is inserted by
some $A_{p+1,j}$. Before this insertion, the
nonzero entry in row $p$ lies in one of the
first $j$ columns, whereas the inserted entry
lies in column $j+1$. Thus
\begin{equation*}
    c_p(g)<c_{p+1}(g),
    \qquad
    \alpha_{p+1}(g)=1.
\end{equation*}
In either case, Lemma~\ref{lem:left-descent-criterion}
implies that $s_p\notin D_L(g)$. 

It remains to consider $p\notin P$. By the above argument, we only need to consider when $p+1\notin P$. This means that row $p$ and row $p+1$ are not inserted by an $A$-block.
By Lemma~\ref{lem:AT-block-row-structure},
these two rows come from rows $u,v$ of $U$ where $u<v$.
Since $p\geq 2$, then $u\ge2$.


Suppose that $k=0$, then $U=I_n$, so their column indices
increase and both nonzero entries equal $1$.
Lemma~\ref{lem:left-descent-criterion}
therefore gives $s_p\notin D_L(g)$.

Suppose that $k>0$.
If $c_u(U)<c_v(U)$, the strict decrease of the
first $k+1$ column indices implies that
$v\ge k+2$.
Hence $\alpha_v(U)=1$ by
Lemma~\ref{lem:T-block-row-structure}.

If $c_u(U)>c_v(U)$, then $u\le k$:
indeed, $c_{k+1}(U)=1$, and the column indices
after row $k+1$ increase.
Since $u\ge2$, the same lemma gives
$\alpha_u(U)\ne1$.

In either case,
Lemma~\ref{lem:left-descent-criterion}
implies that $s_p\notin D_L(g)$.
This proves the forward direction.

{\framebox{Sufficiency: ($s_p\in D_{L}(g)\Leftarrow p\in P \text{ and } p+1\notin P$)}} Suppose that $p\in P$ and $p+1\notin P$. We claim that $s_p \in D_L(g)$. 
Let $A_{p,j}$ be the block corresponding to row $p$.
As observed above, its nonzero entry comes from
row $j+1$ of $I_n$. Hence
\begin{equation*}
    c_p(g)=j+1,
    \qquad
    \alpha_p(g)=1.
\end{equation*}
Immediately before $A_{p,j}$ is applied, the
nonzero entry in row $p$ lies in one of the
first $j$ columns.
By Observation~\ref{obs:canonical-block-row-action},
this row is moved to position $p+1$.
Since $p+1\notin P$, every subsequently applied
$A$-block fixes both rows $p$ and $p+1$.
Consequently,
\begin{equation*}
    c_{p+1}(g)\le j<j+1=c_p(g).
\end{equation*}
By Lemma~\ref{lem:left-descent-criterion},
we conclude that $s_p\in D_L(g)$. This proves the backward direction.






Therefore, we conclude that
\begin{equation*}
    D_L(g)\cap\{s_2,\ldots,s_{n-1}\}
    =
    \{s_p:p\in P,\ p+1\notin P\}.
\end{equation*}








It remains to determine the left descents among the
$t$-generators.

Suppose first that $2\in P$, and let $A_{2,j}$
be the corresponding block.
By Lemma~\ref{lem:AT-block-row-structure},
\begin{equation*}
    c_2(g)=j+1,
    \qquad
    \alpha_2(g)=1.
\end{equation*}
Moreover, $c_1(g)=c_1(U)$.
If $k=0$, then $c_1(g)=1$.
If $k>0$, Lemma~\ref{lem:T-block-row-structure}
gives $c_1(g)=h_1+1<j+1$.
Thus, in either case,
\begin{equation*}
    c_1(g)<c_2(g),
    \qquad
    \alpha_2(g)=1.
\end{equation*}
By Lemma~\ref{lem:left-descent-criterion},
no $t$-generator belongs to $D_L(g)$.

Now suppose that $2\notin P$.
By Lemma~\ref{lem:AT-block-row-structure},
the first two rows of $g$ coincide with those of $U$.
If $k=0$, then $U=I_n$, so no $t$-generator
belongs to $D_L(g)$.
If $k>0$, Lemma~\ref{lem:T-block-row-structure}
gives
\begin{equation*}
    c_1(g)>c_2(g),
    \qquad
    \alpha_1(g)=w^{-a_1}.
\end{equation*}
Hence, by Lemma~\ref{lem:left-descent-criterion},
$t_{a_1}$ is the unique $t$-generator in $D_L(g)$.
This completes the proof.
\end{proof}

The preceding lemma determines which generators can
occur as the first letter of a reduced expression.
We now show that any such generator can be moved to
the beginning of the canonical reduced expression
using only commutation relations, and that removing
it preserves the required block structure. 

\begin{lem}\label{lem:canonical-prefix-removal}
Let $m\ge3$ and let $g\in G(m,m,n)$ have canonical
reduced expression
\begin{equation*}
    L(g)=
    A_{p_1,j_1}\cdots A_{p_r,j_r}
    T_{a_1,h_1}\cdots T_{a_k,h_k},
\end{equation*}
where $r,k\ge0$, the second indices of all blocks
are strictly decreasing,
\begin{equation*}
    p_1>p_2>\cdots>p_r\ge2,
\quad
\text{and}
\quad
    a_i\ne a_{i+1}
    \qquad (1\le i<k).
\end{equation*}

Then, for every $x\in D_L(g)$, the word $L(g)$
is commutation equivalent to $xL(xg)$.
Moreover, $L(xg)$ has the same block structure
and satisfies the same conditions on its parameters.
\end{lem}

\begin{proof}
Let $P=\{p_1,\ldots,p_r\}$.
By Lemma~\ref{lem:canonical-left-descents},
there are two possibilities for $x$.

First, suppose $x=s_p$ for some $p\in P$
with $p+1\notin P$.
Let $A_{p,j}$ be the $A$-block whose initial
index is $p$.

Consider any $A$-block $A_{q,h}$ preceding
$A_{p,j}$ in $L(g)$.
Since the initial indices of the $A$-blocks
are strictly decreasing, we have $q>p$.
Moreover, since $p+1\notin P$, we must have
$q\ge p+2$.

Every generator occurring in $A_{q,h}$ is
of the form $s_i$ with $i\ge q\ge p+2$,
and hence commutes with $s_p$.
Therefore, the first letter $s_p$ of
$A_{p,j}$ can be moved to the beginning
of $L(g)$ using only commutation relations. 

After removing $s_p$, the block $A_{p,j}$
is replaced by $A_{p+1,j}$ if $p<j$,
and disappears if $p=j$.
Since $p+1\notin P$, the initial indices of
the remaining $A$-blocks are still strictly
decreasing. All other conditions remain unchanged.

Now suppose $x=t_{a_1}$.
By Lemma~\ref{lem:canonical-left-descents},
we have $k>0$ and $2\notin P$.
Thus every generator occurring in an $A$-block
is of the form $s_j$ with $j\ge3$.
Since $t_{a_1}$ commutes with every such generator,
it can be moved to the beginning of $L(g)$.

By definition,
\begin{equation*}
    T_{a_1,h_1}=t_{a_1}s_2s_3\cdots s_{h_1}.
\end{equation*}
After moving $t_{a_1}$ to the beginning of $L(g)$
and removing it, the remaining part of the first
$T_{a_1,h_1}$ is
\begin{equation*}
\begin{aligned}
    s_2s_3\cdots s_{h_1}=A_{2,h_1} \quad \text{if} \quad h_1 \ge 2
\end{aligned}
\end{equation*}
and vanishes if $h_1=1$. 
Since all preceding $A$-blocks have initial
indices greater than $2$, the new $A$-blocks
still have strictly decreasing initial indices.
The remaining $T$-blocks are unchanged, so
all required conditions are preserved.

In either case, moving $x$ to the beginning
uses only commutation relations.
Deleting $x$ leaves a reduced expression for
$xg$ in canonical block form.
By Proposition~\ref{prop:canonical-reduced-expression},
this expression is $L(xg)$.
\end{proof}

We now combine the preceding results to obtain
a characterization of fully commutative elements
in terms of their canonical reduced expressions. 

\begin{thm}\label{thm:FC-characterization}
Let $m\ge3$ and let $g\in G(m,m,n)$.
Then $g$ is fully commutative if and only if
its canonical reduced expression has the form
\begin{equation*}
    L(g)=
    A_{p_1,j_1}\cdots A_{p_r,j_r}
    T_{a_1,h_1}\cdots T_{a_k,h_k},
\end{equation*}
where $r,k\ge0$, either sequence of blocks may be empty,
the second indices of all blocks are strictly
decreasing from left to right, and
\begin{equation*}
    p_1>p_2>\cdots>p_r\ge2,
    \qquad
    a_i\ne a_{i+1}
    \quad (1\le i<k).
\end{equation*}
\end{thm}

\begin{proof}
We first prove necessity. Suppose that $g$ is fully
commutative. By Corollary~\ref{cor:fc-block-types},
every nonempty block in $L(g)$ is either an $A$-block
or a $T$-block. By Lemma~\ref{lem:A-before-T},
all $A$-blocks precede all $T$-blocks.
Moreover, Lemma~\ref{lem:A-block-order} implies that
the initial indices of the $A$-blocks are strictly
decreasing, while Lemma~\ref{lem:T-block-indices}
shows that consecutive $T$-blocks have distinct
$t$-indices. 
By Proposition~\ref{prop:canonical-reduced-expression}, the second indices of all
nonempty canonical blocks are strictly decreasing.
In particular, if both sequences of blocks are
nonempty, then $j_r>h_1$.
Thus $L(g)$ has the required form.

We now prove sufficiency by induction on
$\ell_{\mathrm{CP}}(g)$.
The case $\ell_{\mathrm{CP}}(g)=0$ is immediate.

Suppose that $\ell_{\mathrm{CP}}(g)>0$ and that
$L(g)$ satisfies the stated conditions.
Let
\begin{equation*}
    g=xr_2\cdots r_\ell
\end{equation*}
be any reduced expression, where $x\in\mathcal S$.
Then $x\in D_L(g)$.

By Lemma~\ref{lem:canonical-prefix-removal},
$L(g)$ is commutation equivalent to $xL(xg)$,
and $L(xg)$ satisfies the same conditions.
Since
\begin{equation*}
    \ell_{\mathrm{CP}}(xg)
    =
    \ell_{\mathrm{CP}}(g)-1,
\end{equation*}
the induction hypothesis implies that $xg$
is fully commutative.

Consequently, $r_2\cdots r_\ell$ is commutation
equivalent to $L(xg)$, and hence
\begin{equation*}
    xr_2\cdots r_\ell
    \sim xL(xg)
    \sim L(g),
\end{equation*}
where $\sim$ denotes commutation equivalence.

Thus every reduced expression for $g$ is
commutation equivalent to $L(g)$.
Therefore $g$ is fully commutative.
\end{proof}

To relate the canonical block characterization to
matrix patterns, we first describe the positions of the nonzero
entries contributed by the canonical blocks.

Recall that an entry of a sequence is a
\emph{left-to-right minimum}
(respectively, a \emph{left-to-right maximum})
if it is smaller (respectively, larger) than
every entry preceding it.
An entry is a \emph{right-to-left minimum} if
it is smaller than every entry following it.
A left-to-right minimum is called
\emph{interior} if it is neither the first nor
the last left-to-right minimum.


\begin{prop}\label{prop:canonical-block-record-structure}
Let $m\ge3$ and $n\ge2$, and let $g\in G(m,m,n)$
be fully commutative. Write its canonical reduced
expression as
\begin{equation*}
    L(g)=
    A_{p_1,j_1}\cdots A_{p_r,j_r}
    T_{a_1,h_1}\cdots T_{a_k,h_k},
\end{equation*}
as in Theorem~\ref{thm:FC-characterization}.
Set
\begin{equation*}
    U=T_{a_1,h_1}\cdots T_{a_k,h_k}, \quad \text{and} \quad
    \pi=(c_1(g),\ldots,c_n(g)).
\end{equation*}
Then the following statements hold:
\begin{enumerate}
\item[(i)] The first $k+1$ rows of $U$ are retained
in $g$ in their original relative order.
The column indices of the nonzero entries in
these rows are precisely the left-to-right
minima of $\pi$, namely
\begin{equation*}
    h_1+1,\ldots,h_k+1,1,
\end{equation*}
listed in their order of appearance.

    \item[(ii)] For each $1\le s\le r$, the entry
    \begin{equation*}
        c_{p_s}(g)=j_s+1,
    \end{equation*}
    inserted by $A_{p_s,j_s}$, is a
    left-to-right maximum of $\pi$.

    \item[(iii)] Consider the nonzero entries of $U$
with row indices in
$[k+2,n]\setminus\{j_1+1,\ldots,j_r+1\}$.
Their column indices are right-to-left minima
of $\pi$.
\end{enumerate}

Consequently, every middle entry of a decreasing
triple in $\pi$ is an interior left-to-right
minimum of $\pi$.
\end{prop}

\begin{proof}
By the definition of $U$ and
Lemma~\ref{lem:T-block-row-structure}, the nonzero
entries in the first $k+1$ rows of $U$ have the
stated strictly decreasing column indices.
The nonzero entries in rows $k+2,\ldots,n$ have
strictly increasing column indices.

For each $A_{p_s,j_s}$, every $T$-block has
second index smaller than $j_s$.
Hence $U$ agrees with $I_n$ outside its
upper-left $j_s\times j_s$ submatrix.
In particular, $c_1(U)\le j_s$.
Since the decreasing sequence consists of $k+1$
positive integers, we also have $c_1(U)\ge k+1$.
Thus
\begin{equation*}
    j_s+1>c_1(U)\ge k+1.
\end{equation*}
By Lemma~\ref{lem:AT-block-row-structure}, the first
$k+1$ rows of $U$ are therefore retained in $g$
in their original relative order. 
Each $A_{p_s,j_s}$ fixes the first row and
inserts into position $p_s$ a row whose unique
nonzero entry is $1$ in column $j_s+1$.
Since
\begin{equation*}
    j_s+1>c_1(U)=c_1(g),
\end{equation*}
the value $j_s+1$ cannot be a left-to-right
minimum of $\pi$.

The column indices listed in~(i) remain in
decreasing order, and every value $j_s+1$
is larger than all of them.
Moreover, the column indices of the nonzero
entries in all other retained rows of $U$
occur after $1$ in $\pi$.
Hence the values listed in~(i) are precisely
the left-to-right minima of $\pi$.
This proves~(i).

For~(ii), apply the $A$-blocks to $U$ from right
to left and consider $A_{p_s,j_s}$.
All blocks to its right are supported in the
first $j_s$ rows and columns.
Hence, immediately before this block is applied,
the nonzero entries in rows $1,\ldots,p_s-1$
have column indices at most $j_s$.
The block inserts an entry in column $j_s+1$
into row $p_s$.
Every subsequently applied $A$-block has initial
index greater than $p_s$, so it fixes the first
$p_s$ rows.
Therefore $c_{p_s}(g)=j_s+1$ is larger than every
entry preceding it in $\pi$, proving~(ii).

For~(iii), Lemma~\ref{lem:AT-block-row-structure}
shows that the rows of $U$ with indices in
$[k+2,n]\setminus\{j_1+1,\ldots,j_r+1\}$
are retained in $g$ in their original relative
order.
Consider the column index of the nonzero entry
in any one of these rows.
Every entry following this column index in $\pi$
either comes from a later row of $U$, and is
larger by Lemma~\ref{lem:T-block-row-structure},
or is inserted by an $A$-block, and is larger
by~(ii).
Thus each specified column index is a
right-to-left minimum.

Finally, let $x,y,z$ be entries of $\pi$
appearing in this order, with $x>y>z$.
The value $y$ is neither a left-to-right maximum,
since $x>y$, nor a right-to-left minimum,
since $z<y$.
By~(ii) and~(iii), it therefore cannot come
from a row inserted by an $A$-block or from
a retained row of $U$ with index greater
than $k+1$.
Thus $y$ comes from one of the first $k+1$
rows of $U$ and is a left-to-right minimum of $\pi$
by~(i). Since $x$ precedes $y$ and $z<y$, this minimum
is neither the first nor the last left-to-right
minimum of $\pi$.
Hence it is interior.
\end{proof}

\begin{figure}[H]
    \centering
    \definecolor{FCblue}{HTML}{245B9E}
    \definecolor{FCgreen}{HTML}{16745C}
    \definecolor{FCorange}{HTML}{B35412}
    \begin{tikzpicture}[
        x=0.65cm, y=0.65cm,
        zero/.style={text=black!42, font=\small, inner sep=0pt},
        index/.style={text=black!65, font=\scriptsize, inner sep=0pt},
        head entry/.style={
            circle, draw=FCblue, fill=FCblue!9, text=FCblue,
            line width=0.8pt, minimum size=5.7mm,
            inner sep=0pt, font=\normalsize},
        tail entry/.style={
            diamond, aspect=1, draw=FCgreen, fill=FCgreen!9,
            text=FCgreen, line width=0.8pt,
            minimum size=5.7mm, inner sep=0pt, font=\normalsize},
        inserted entry/.style={
            rectangle, draw=FCorange, fill=FCorange!9,
            text=FCorange, line width=0.8pt,
            minimum size=5.7mm, inner sep=0pt, font=\normalsize}
    ]
        \node[font=\small] at (9.1,2.8)
            {$g\in G(3,3,8),\qquad w^3=1,\quad w\ne1$};
        \node[font=\normalsize] at (9.1,1.65)
            {$L(g)=A_{4,7}A_{2,5}
              \underbrace{T_{0,3}T_{1,2}T_{0,1}}_{U}$};

        \foreach \r in {1,...,8} {
            \node[index] at (-0.72,0.5-\r) {$\r$};
            \node[index] at (\r-0.5,0.45) {$\r$};
            \foreach \c in {1,...,8} {
                \node[zero] at (\c-0.5,0.5-\r) {$0$};
            }
        }
        \draw[line width=0.8pt]
            (0.02,0.05) -- (-0.22,0.05)
            -- (-0.22,-8.05) -- (0.02,-8.05);
        \draw[line width=0.8pt]
            (7.98,0.05) -- (8.22,0.05)
            -- (8.22,-8.05) -- (7.98,-8.05);

        \node[head entry] at (3.5,-0.5) {$1$};
        \node[head entry] at (2.5,-2.5) {$w^2$};
        \node[head entry] at (1.5,-4.5) {$w$};
        \node[head entry] at (0.5,-5.5) {$1$};

        \node[tail entry] at (4.5,-6.5) {$1$};
        \node[tail entry] at (6.5,-7.5) {$1$};

        \node[inserted entry] at (5.5,-1.5) {$1$};
        \node[inserted entry] at (7.5,-3.5) {$1$};

        \node[head entry] at (9.55,-0.55) {\phantom{$1$}};
        \node[anchor=west, text=FCblue, font=\small\bfseries]
            at (10.15,-0.55) {First four rows of $U$};
        \node[anchor=north west, align=left, font=\small]
            at (10.15,-1.05)
            {Left-to-right minima: $4,3,2,1$.\\
             Interior entries: $w^2,w\ne1$.};

        \node[tail entry] at (9.55,-3.2) {\phantom{$1$}};
        \node[anchor=west, text=FCgreen, font=\small\bfseries]
            at (10.15,-3.2) {Retained rows $5,7$ of $U$};
        \node[anchor=north west, align=left, font=\small]
            at (10.15,-3.7)
            {Column indices $5,7$: right-to-left minima.\\
             Both entries equal $1$.};

        \node[inserted entry] at (9.55,-5.85) {\phantom{$1$}};
        \node[anchor=west, text=FCorange, font=\small\bfseries]
            at (10.15,-5.85) {$A$-block insertions};
        \node[anchor=north west, align=left, font=\small]
            at (10.15,-6.35)
            {Column indices $6,8$: left-to-right maxima.\\
             Both entries equal $1$.};
    \end{tikzpicture}
    \caption{The three sources of the nonzero entries in an FC matrix.}
    \label{fig:FC-matrix-row-structure}
\end{figure}
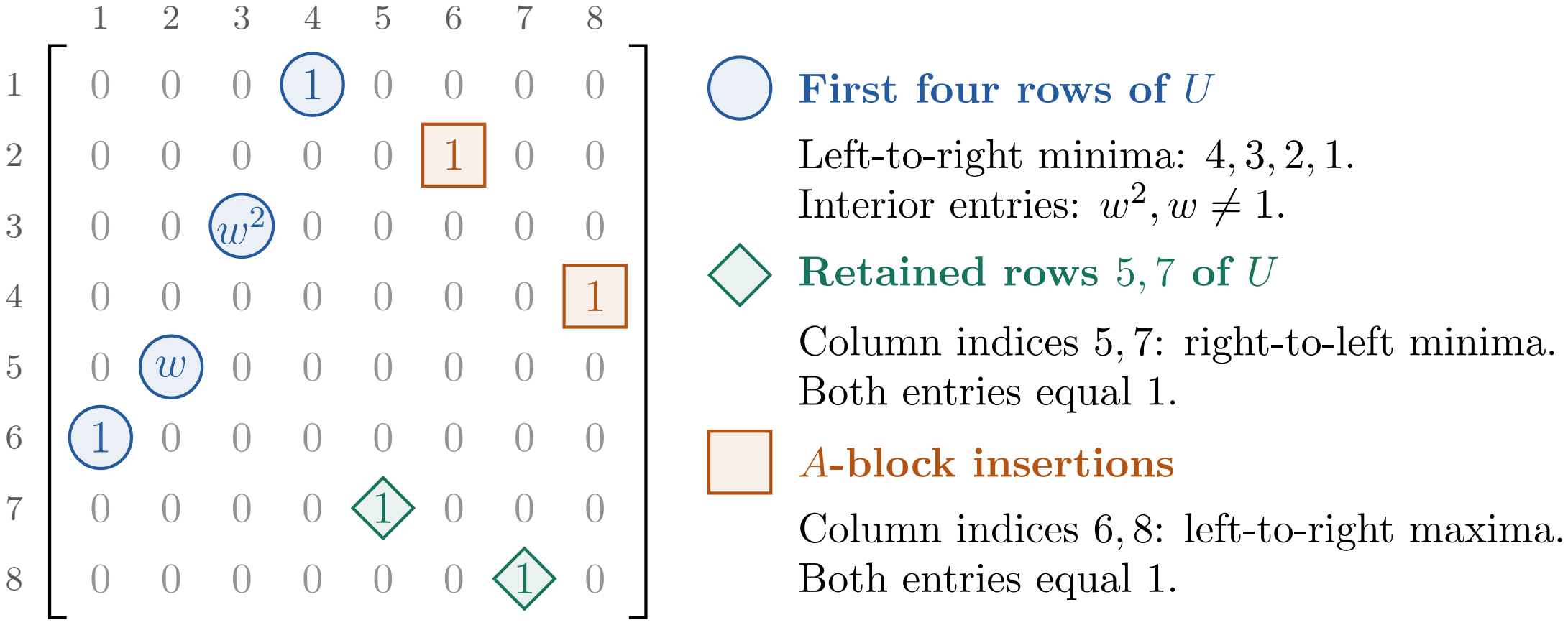

Figure~\ref{fig:FC-matrix-row-structure}
illustrates the three sources of the nonzero
entries described in
Proposition~\ref{prop:canonical-block-record-structure}.

The canonical characterization also gives a criterion
that can be read directly from the matrix of an element.


\begin{cor}\label{cor:FC-matrix-criterion}
Let $m\ge3$ and $n\ge2$, and let $g\in G(m,m,n)$.
For each $i\in[n]$, let $c_i=c_i(g)$ be the column
index of the unique nonzero entry in row $i$, and write
$\alpha_i=\alpha_i(g)=g_{i,c_i}$.

Then $g$ is fully commutative if and only if both
of the following conditions hold:
\begin{enumerate}
    \item[(i)] There are no indices $1\le i<j\le n$
    such that
    \begin{equation*}
        c_i<c_j
        \qquad\text{and}\qquad
        \alpha_j\ne1.
    \end{equation*}

    \item[(ii)] There are no indices $1\le i<j<k\le n$
    such that
    \begin{equation*}
        c_i>c_j>c_k
        \qquad\text{and}\qquad
        \alpha_j=1.
    \end{equation*}
\end{enumerate}

\end{cor}

\begin{proof}

Since $g$ is a monomial matrix,
$\pi=(c_1,\ldots,c_n)$ is a permutation of $[n]$.
Suppose first that $g$ is fully commutative.

By Proposition~\ref{prop:canonical-block-record-structure}(i)
and Lemmas~\ref{lem:T-block-row-structure}
and~\ref{lem:AT-block-row-structure},
we have $\alpha_j=1$ whenever $c_j$ is not
a left-to-right minimum of $\pi$, and
$\alpha_j\ne1$ whenever $c_j$ is an interior
left-to-right minimum of $\pi$.

If $i<j$ and $c_i<c_j$, then $c_j$ is not
a left-to-right minimum of $\pi$.
Hence $\alpha_j=1$, proving condition~(i).

Now suppose that $i<j<\ell$ and
$c_i>c_j>c_\ell$.
By Proposition~\ref{prop:canonical-block-record-structure},
$c_j$ is an interior left-to-right minimum
of $\pi$.
Hence $\alpha_j\ne1$, proving condition~(ii).

Conversely, suppose that conditions~(i) and~(ii) hold.
Let
\begin{equation*}
    u_1>u_2>\cdots>u_{k+1}=1
\end{equation*}
be the values of the left-to-right minima of $\pi$,
listed in their order of appearance.
Let $\beta_1,\ldots,\beta_{k+1}$ be the corresponding
nonzero entries of $g$.
In particular, $u_1=c_1$.

Condition~(i) implies that every nonzero entry
outside these positions equals $1$.
Each interior minimum is the middle entry of a
decreasing triple, obtained by taking the preceding
and following minima.
Thus condition~(ii) gives
\begin{equation*}
    \beta_s\ne1
    \qquad (2\le s\le k).
\end{equation*}
Since the product of the nonzero entries of $g$
is $1$, we also have
\begin{equation*}
    \beta_1\cdots\beta_{k+1}=1.
\end{equation*}

If $k>0$, set $h_s=u_s-1$ and choose
$a_s\in\mathbb Z/m\mathbb Z$ uniquely by
\begin{equation*}
    w^{-a_s}=\beta_1\cdots\beta_s
    \qquad (1\le s\le k).
\end{equation*}
Then
\begin{equation*}
    h_1>\cdots>h_k\ge1.
\end{equation*}
Moreover,
\begin{equation*}
    w^{a_s-a_{s+1}}=\beta_{s+1}\ne1
    \qquad (1\le s<k),
\end{equation*}
so $a_s\ne a_{s+1}$ for $1\le s<k$.
Define
\begin{equation*}
    U=T_{a_1,h_1}\cdots T_{a_k,h_k}
    \in G(m,m,n).
\end{equation*}
By Lemma~\ref{lem:T-block-row-structure},
the first $k+1$ rows of $U$ have column indices
$u_1,\ldots,u_{k+1}$ and nonzero entries
$\beta_1,\ldots,\beta_{k+1}$, respectively.
The remaining column indices occur in increasing
order, with nonzero entries equal to $1$.

If $k=0$, then $u_1=1$ and $\beta_1=1$.
In this case, set $U=I_n$, which has the same
description.

Let $P$ be the set of positions $p$ such that
$c_p$ is not a left-to-right minimum and
$c_q<c_p$ for some $q>p$.
For every $p\in P$, condition~(i) gives
$\alpha_p=1$.
Condition~(ii) then implies that every entry
preceding $c_p$ is smaller than $c_p$:
otherwise, such a preceding entry, $c_p$,
and the smaller entry to its right would form
a forbidden decreasing triple.

Consequently, the values $c_p$ for $p\in P$
increase as their positions increase, and
\begin{equation*}
    c_p>c_1,
    \qquad
    2\le p\le c_p-1.
\end{equation*}
The last inequality follows because the $p-1$
preceding entries and at least one following entry
are all smaller than $c_p$.

Write
\begin{equation*}
    P=\{p_1>\cdots>p_r\},
    \qquad
    j_s=c_{p_s}-1
    \quad (1\le s\le r).
\end{equation*}
Then
\begin{equation*}
    j_1>\cdots>j_r,
    \qquad
    2\le p_s\le j_s\le n-1.
\end{equation*}
If $k>0$, we also have $j_s>h_1$ for every $s$,
since $c_{p_s}>c_1=h_1+1$.

Deleting the entries in positions $P$ from $\pi$
leaves the minima $u_1,\ldots,u_{k+1}$ followed
by the remaining entries in increasing order.
Indeed, every entry preceding $1$ that is not a
left-to-right minimum has a smaller entry to its
right and hence is deleted.
Any entry that remains after $1$ has no smaller
entry to its right, so the remaining entries
increase.


When $k>0$, every $T$-block in $U$ acts only on
the first $u_1=h_1+1$ coordinates.
When $k=0$, we have $U=I_n$.
Thus, in either case, $U$ fixes every row with
index greater than $u_1$.
In particular, row $j_s+1$ of $U$ has its unique
nonzero entry equal to $1$ in column $j_s+1$.

Combining this with the column order and weights
described above, we conclude that the rows of $g$
outside $P$ are precisely the rows of $U$ with
indices $j_1+1,\ldots,j_r+1$ removed, preserving
their order.

Now set
\begin{equation*}
    g'=A_{p_1,j_1}\cdots A_{p_r,j_r}U.
\end{equation*}
The second indices of all blocks are strictly
decreasing, so
Proposition~\ref{prop:canonical-reduced-expression}
shows that the displayed word is $L(g')$.
By Lemma~\ref{lem:AT-block-row-structure},
the rows of $g'$ indexed by $P$ have nonzero
entries equal to $1$ in columns
$j_s+1=c_{p_s}$, respectively.
Its remaining rows are the rows of $U$ with indices
$j_1+1,\ldots,j_r+1$ removed, in their original order.
Thus $g'=g$.

The resulting canonical reduced expression of $g$
satisfies all the conditions of
Theorem~\ref{thm:FC-characterization}.
Hence $g$ is fully commutative.
\end{proof}

\begin{cor}\label{cor:FC-forbidden-submatrices}
Let $m\ge3$ and $n\ge2$, and let $g\in G(m,m,n)$.
Then $g$ is fully commutative if and only if
it contains no submatrix of either of the
following forms:
\begin{equation*}
    \begin{bmatrix}
        \ast & 0 \\
        0 & \beta
    \end{bmatrix}
    \qquad (\beta\ne1),
    \qquad\qquad
    \begin{bmatrix}
        0 & 0 & \ast \\
        0 & 1 & 0 \\
        \ast & 0 & 0
    \end{bmatrix}.
\end{equation*}
Here $\beta$ is a nonzero entry different from $1$,
and each occurrence of $\ast$ denotes an arbitrary
nonzero entry; different stars need not represent
the same value.
The selected rows and columns retain their original
order and need not be consecutive.
No condition is imposed on the product of the
nonzero entries in either displayed submatrix.
\end{cor}

The following examples illustrate how full commutativity
can be checked either from the canonical reduced expression
or directly from the matrix.

\begin{example}\label{ex:FC-matrix-criterion}
Let $w$ be a primitive third root of unity, and consider
\begin{equation*}
    g=
    \begin{bmatrix}
        0   & 0   & w^2 & 0 & 0\\
        0   & 0   & 0   & 1 & 0\\
        0   & 0   & 0   & 0 & 1\\
        0   & w^2 & 0   & 0 & 0\\
        w^2 & 0   & 0   & 0 & 0
    \end{bmatrix}
    \in G(3,3,5).
\end{equation*}
Its canonical reduced expression is
\begin{equation*}
        L(g)
        =A_{3,4}A_{2,3}T_{1,2}T_{2,1}
        =(s_3s_4)(s_2s_3)(t_1s_2)t_2.
\end{equation*}
The second indices of the blocks are strictly decreasing,
\begin{equation*}
    4>3>2>1,
\end{equation*}
the initial indices of the $A$-blocks satisfy $3>2$,
and the two $T$-blocks have distinct parameters.
Thus Theorem~\ref{thm:FC-characterization}
implies that $g$ is fully commutative.

We can also verify this directly from the matrix using
Corollary~\ref{cor:FC-matrix-criterion}.
The nonzero entries different from $1$ occur in positions
$(1,3)$, $(4,2)$, $(5,1)$.
None of these entries has a nonzero entry strictly
northwest of it, so the first forbidden configuration
does not occur.
The entries equal to $1$ occur in positions $(2,4)$
and $(3,5)$.
Neither has a nonzero entry strictly northeast of it,
so the second forbidden configuration does not occur
either.
Therefore the matrix criterion also shows that
$g$ is fully commutative.
\end{example}

The next example has the same positions of nonzero
entries, but different weights.

\begin{example}\label{ex:non-FC-matrix-criterion}
With $w$ as in the preceding example, consider
\begin{equation*}
    h=
    \begin{bmatrix}
        0 & 0 & w^2 & 0 & 0\\
        0 & 0 & 0   & 1 & 0\\
        0 & 0 & 0   & 0 & 1\\
        0 & 1 & 0   & 0 & 0\\
        w & 0 & 0   & 0 & 0
    \end{bmatrix}
    \in G(3,3,5).
\end{equation*}
Its canonical reduced expression is
\begin{equation*}
        L(h)
        =A_{3,4}A_{2,3}T_{1,2}T_{1,1}
        =(s_3s_4)(s_2s_3)(t_1s_2)t_1.
\end{equation*}
The two consecutive $T$-blocks have the same parameter.
Hence this expression does not satisfy the conditions
of Theorem~\ref{thm:FC-characterization},
and $h$ is not fully commutative.

The same conclusion follows directly from the matrix.
Selecting rows $1,4,5$ and columns $1,2,3$, in their
original order, gives the submatrix
\begin{equation*}
    \begin{bmatrix}
        0 & 0 & w^2\\
        0 & 1 & 0\\
        w & 0 & 0
    \end{bmatrix}.
\end{equation*}
This is the second forbidden configuration in
Corollary~\ref{cor:FC-forbidden-submatrices}.
Therefore the matrix criterion also shows that
$h$ is not fully commutative.
\end{example}






\section{Connections to Types A and D}\label{sec:connections-types-A-D}


We first relate full commutativity in $G(m,m,n)$
to full commutativity in $S_n$ by forgetting
the weights of a monomial matrix. 

Let
\begin{equation*}
    \phi:G(m,m,n)\longrightarrow S_n
\end{equation*}
be the group homomorphism obtained by replacing
every nonzero matrix entry by $1$, where $S_n$
is identified with the group of permutation matrices, i.e., if $\pi = \pi_1\cdots \pi_n \in S_n$, then each $1$ appears at position $(i,\pi_i)$ of the matrix. Accordingly, we multiply permutations from left
to right, so that $(\pi\sigma)_i=\sigma_{\pi_i}$
for all $i\in[n]$.
Thus
\begin{equation*}
    \phi(t_a)=s_1,
    \quad
    \phi(s_j)=s_j
\qquad \text{for }  a\in\mathbb Z/m\mathbb Z \text{ and }
2\le j\le n-1.
\end{equation*}

For $\sigma\in S_n$, let $\ell(\sigma)$ denote
its Coxeter length with respect to the adjacent
transpositions $s_1,\ldots,s_{n-1}$.
Since $\phi$ maps every generator in
$\mathcal S$ to an adjacent transposition,
we have
\begin{equation*}
    \ell(\phi(g))\le\ell_{\mathrm{CP}}(g)
    \qquad\text{for every }g\in G(m,m,n).
\end{equation*}

We now show that full commutativity with respect
to the Corran--Picantin generating set agrees
with classical full commutativity on the subgroup
$S_n$, and that our canonical block expressions
recover the corresponding type $A$ expressions.

\begin{cor}\label{cor:type-A-321}
Identify $S_n$ with the subgroup of $G(m,m,n)$
consisting of permutation matrices, where $m\ge3$.
For $\sigma\in S_n$, the following are equivalent:
\begin{enumerate}
    \item $\sigma$ is fully commutative in $S_n$.
    \item $\sigma$ is fully commutative with respect
    to the Corran--Picantin generating set.
    \item $\sigma$ avoids the pattern $321$.
\end{enumerate}
\end{cor}

\begin{proof}
The equivalence of (1) and (3) is the classical
characterization of fully commutative permutations;
see \cite{stembridge1996fully}.

We now prove the equivalence of (1) and (2).
Since $\phi(\sigma)=\sigma$ and $s_1=t_0$, we have
\begin{equation*}
    \ell(\sigma)
    \le \ell_{\mathrm{CP}}(\sigma)
    \le \ell(\sigma).
\end{equation*}
Thus the two lengths are equal.

Since all nonzero entries of $\sigma$ are $1$,
Lemma~\ref{lem:left-descent-criterion} implies
that $t_0$ is the only $t$-generator that can
occur as the first letter of a reduced
expression for $\sigma$.
Removing this first generator leaves an
element of $S_n$, so repeating the argument
shows that every Corran--Picantin reduced
expression for $\sigma$ uses only
$s_1=t_0,s_2,\ldots,s_{n-1}$.

Consequently, the reduced expressions for
$\sigma$ in the two generating sets coincide,
and so do the corresponding commutation
relations. Hence (1) and (2) are equivalent.
\end{proof}

In particular, our canonical reduced expression
restricts to the classical type $A$ canonical
expression on $S_n$: the blocks
$s_p s_{p+1}\cdots s_j$ correspond to
$A_{p,j}$ when $p\ge2$ and to $T_{0,j}$
when $p=1$.

We now ask which permutations can be obtained by
forgetting the weights of fully commutative elements
of $G(m,m,n)$.

\begin{definition}\label{def:FC-lift}
Let $m\ge3$ and $n\ge2$, and let $\pi\in S_n$.
An element $g\in G(m,m,n)$ is called a \emph{lift}
of $\pi$ if
\begin{equation*}
    \phi(g)=\pi.
\end{equation*}
If, in addition, $g$ is fully commutative with respect
to the Corran--Picantin generating set, then $g$
is called a \emph{fully commutative lift},
or an \emph{FC lift}, of $\pi$.
\end{definition}

Recall that Stembridge's classical characterization
\cite{stembridge1996fully} states that a permutation
$\pi\in S_n$ is fully commutative with respect to
the usual type $A$ generators if and only if
$\pi$ avoids $321$.
By Corollary~\ref{cor:type-A-321}, every such
permutation, viewed as a permutation matrix in
$G(m,m,n)$, is an FC lift of itself.

A permutation containing $321$ may also admit
an FC lift.
Indeed, the fully commutative element $g$ in
Example~\ref{ex:FC-matrix-criterion} has underlying
permutation $\pi=34521$.
Since $\pi$ contains the pattern $321$, it is not
fully commutative in $S_n$, but $g$ is an FC lift
of $\pi$.

We next characterize the permutations that admit
FC lifts in terms of forbidden patterns.

For a set $\mathcal P$ of permutations, let
$\operatorname{Av}_n(\mathcal P)$ denote the set
of permutations in $S_n$ avoiding every pattern
in $\mathcal P$.

\begin{thm}\label{thm:FC-lift-patterns}
Let $m\ge3$ and $n\ge2$, and set
\begin{equation*}
    \mathcal P=\{1432,2431,4132,4231\}.
\end{equation*}
For $\pi\in S_n$, the following are equivalent.
\begin{enumerate}
    \item The permutation $\pi$ admits an
    FC lift in $G(m,m,n)$.

    \item The middle entry of every occurrence
    of $321$ in $\pi$ is an interior left-to-right
    minimum of $\pi$.

    \item We have
    $\pi\in\operatorname{Av}_n(\mathcal P)$.
\end{enumerate}
\end{thm}

\begin{proof}
Write $\pi=(c_1,\ldots,c_n)$.
We first show that $\pi$ admits an FC lift if
and only if the middle entry of every occurrence
of $321$ in $\pi$ is a left-to-right minimum.


Suppose that $g$ is an FC lift of $\pi$.
By Proposition~\ref{prop:canonical-block-record-structure},
the middle entry of every occurrence of $321$
in $\pi$ is a left-to-right minimum of $\pi$.

Conversely, suppose that the middle entry
of every occurrence of $321$ in $\pi$
is a left-to-right minimum.
Let $i_1<\cdots<i_t$ be the positions of the
left-to-right minima of $\pi$, and set
\begin{equation*}
    u_s=c_{i_s}
    \qquad (1\le s\le t).
\end{equation*}
Thus
\begin{equation*}
    u_1>u_2>\cdots>u_t=1.
\end{equation*}
We construct a lift $g$ by choosing its nonzero entries.
For each $s$, let $\beta_s$ denote the nonzero entry
to be placed in position $(i_s,u_s)$.

If $t=1$, assign weight $1$ to every entry.
The resulting permutation matrix satisfies
both conditions of
Corollary~\ref{cor:FC-matrix-criterion},
and hence is fully commutative.

Now suppose $t\ge2$.
Let $w$ be a primitive $m$-th root of unity.
Assign weight $1$ to every entry that is not
a left-to-right minimum.
At the left-to-right minima, assign the weights
\begin{equation*}
    \beta_1=1,
    \qquad
    \beta_s=w \quad (2\le s\le t-1),
    \qquad
    \beta_t=w^{-(t-2)}.
\end{equation*}
Since their product is $1$, these weights
define an element $g\in G(m,m,n)$ with
$\phi(g)=\pi$.

Condition~(i) of
Corollary~\ref{cor:FC-matrix-criterion}
holds because every nonzero entry outside the
left-to-right minima has weight $1$.
Moreover, the middle entry of a decreasing
triple must be an interior left-to-right
minimum: the first minimum has no preceding
entry, while the last minimum has value $1$.
Every interior minimum has weight $w\ne1$,
so condition~(ii) also holds.
Therefore $g$ is an FC lift of $\pi$.

It remains to characterize the permutations
in which the middle entry of every occurrence
of $321$ is a left-to-right minimum.

Suppose that $x>y>z$ occurs in $\pi$ in this
order, but $y$ is not a left-to-right minimum.
Then some entry $a<y$ occurs before $y$.

If $a$ occurs before $x$, the four entries
$a,x,y,z$ form the pattern $1432$ when $a<z$,
and $2431$ when $z<a<y$.

If $a$ occurs between $x$ and $y$, the four
entries $x,a,y,z$ form the pattern $4132$
when $a<z$, and $4231$ when $z<a<y$.

Conversely, each of the four patterns
$1432$, $2431$, $4132$, and $4231$
contains an occurrence of $321$ whose
middle entry is not a left-to-right minimum.

Therefore every occurrence of $321$ has
a left-to-right minimum as its middle entry
if and only if $\pi$ avoids all four patterns.
This proves the result.
\end{proof}


The avoidance class $\operatorname{Av}_n(\mathcal P)$
has also appeared in the study of single-peaked
preferences in social choice theory
\cite{LacknerLackner2017}.
Moreover, Bruner~\cite{Bruner2015}
gave a bijective enumeration of this class.
Combining her result with
Theorem~\ref{thm:FC-lift-patterns},
we obtain the following corollary.

\begin{cor}\label{cor:FC-lift-permutation-count}
Let $m\ge3$ and $n\ge2$.
The number of permutations in $S_n$ admitting
an FC lift in $G(m,m,n)$ is
\begin{equation*}
    \binom{2n-2}{n-1}.
\end{equation*}
\end{cor}

\begin{proof}
By Theorem~\ref{thm:FC-lift-patterns},
the permutations admitting FC lifts are precisely
those in 
\begin{equation*}
    \operatorname{Av}_n(1432,2431,4132,4231). 
\end{equation*}
By \cite[Theorem~1]{Bruner2015}, we have
\begin{equation*}
    |\operatorname{Av}_n(\mathcal P)|
    =
    \binom{2n-2}{n-1}.
\end{equation*}
\end{proof}

The preceding corollary counts the permutations
that admit FC lifts. We now determine the number
of FC lifts of each such permutation.
For fixed $m$, this number depends only on the
number of its left-to-right minima. 

\begin{cor}\label{cor:FC-lift-count}
Let $m\ge3$ and $n\ge2$, and let
$\pi\in\operatorname{Av}_n(\mathcal P)$.
Suppose that $\pi$ has $t$ left-to-right minima.
Then
\begin{equation*}
    \left|
        \left\{
            g\in G(m,m,n):
            \phi(g)=\pi,\ 
            g\text{ is FC}
        \right\}
    \right|
    =
    \begin{cases}
        1, & t=1,\\
        m(m-1)^{t-2}, & t\ge2.
    \end{cases}
\end{equation*}
\end{cor}

\begin{proof}

Since $\pi$ is fixed, every lift $g$ of $\pi$
has the same nonzero positions.
Different assignments of $m$-th roots of unity
to these positions give different matrices.
Thus, to count the FC lifts of $\pi$, we need
to determine which assignments yield a valid FC lift. 

By condition~(i) of
Corollary~\ref{cor:FC-matrix-criterion},
every weight outside the left-to-right minima
must equal $1$.
By condition~(ii), every interior left-to-right
minimum must have weight different from $1$,
since it is the middle entry of a decreasing
triple.

Conversely, by Theorem~\ref{thm:FC-lift-patterns},
the middle entry of every decreasing triple in
$\pi$ is an interior left-to-right minimum.
Thus these restrictions on the weights,
together with the requirement that their
product be $1$, are sufficient for both
conditions of
Corollary~\ref{cor:FC-matrix-criterion}.

If $t=1$, all weights except the one at the
unique left-to-right minimum are fixed as $1$.
The product condition forces the remaining
weight to equal $1$ as well.
Thus there is exactly one FC lift.

Suppose that $t\ge2$.
At each of the $t-2$ interior left-to-right
minima, we may independently choose any
$m$-th root of unity other than $1$.
This gives $(m-1)^{t-2}$ choices.
The weight at the first minimum may be any
$m$th root of unity, giving another $m$ choices.
Once these weights are chosen, the weight at
the last minimum is uniquely determined by
the requirement that their product be $1$.

Every such choice gives an FC lift, and different
choices give different matrices with underlying
permutation $\pi$.
Therefore the number of FC lifts is
\begin{equation*}
    m(m-1)^{t-2}.
\end{equation*}
\end{proof}

\begin{example}\label{ex:FC-lift-count}
Consider $\pi=34521\in S_5$.
Its left-to-right minima are $3,2,1$,
so $t=3$.
By Corollary~\ref{cor:FC-lift-count},
the number of FC lifts of $\pi$ in
$G(m,m,5)$ is $m(m-1)$.
In particular, $\pi$ has $6$ FC lifts
in $G(3,3,5)$.
\end{example}

We next consider the connection with Coxeter groups
of type $D$. Recall that $G(2,2,n)$ is the Coxeter
group of type $D_n$ for $n\ge4$.
When $m$ is even, there is a natural group
homomorphism
\begin{equation*}
    \rho:G(m,m,n)\longrightarrow G(2,2,n)
\end{equation*}
obtained by replacing each nonzero entry $w^a$
by $(-1)^a$.
In particular,
\begin{equation*}
    \rho(t_a)=t_{a\bmod 2},
    \qquad
    \rho(s_j)=s_j.
\end{equation*}
Unlike the restriction to $S_n$ considered above,
this projection does not preserve full commutativity,
as illustrated by the following example.

\begin{example}
Let $m=4$ and $n\ge4$. Consider
\begin{equation*}
    g=T_{1,2}T_{3,1}=t_1s_2t_3
    \in G(4,4,n).
\end{equation*}
By Theorem~\ref{thm:FC-characterization},
$g$ is fully commutative.
However,
\begin{equation*}
    \rho(g)=t_1s_2t_1=s_2t_1s_2.
\end{equation*}
These are two reduced expressions that are
not commutation equivalent. Hence $\rho(g)$
is not fully commutative in $D_n$.

Conversely, consider
\begin{equation*}
    h=t_0t_2=t_1t_3
    \in G(4,4,n).
\end{equation*}
The two displayed expressions are reduced
and are not commutation equivalent.
Thus $h$ is not fully commutative.
On the other hand,
\begin{equation*}
    \rho(h)=t_0t_0=e,
\end{equation*}
which is fully commutative in $D_n$.
\end{example}

\section{Enumeration via Dyck paths}
\label{sec:enumeration}

We now use Theorem~\ref{thm:FC-characterization}
to enumerate fully commutative elements of $G(m,m,n)$
with respect to the Corran--Picantin generating set.
We first relate the possible $A$-blocks of their
canonical reduced expressions to Dyck paths.
Combining this correspondence with the choices of
$T$-blocks will yield an explicit counting formula
and a generating function.

Throughout this section, we assume $m\ge3$, and
full commutativity is understood with respect to
the Corran--Picantin generating set.
For $n\ge 2$, let
\begin{equation*}
    N_{m,n}
    =
    \#\{g\in G(m,m,n):g\text{ is fully commutative}\}.
\end{equation*}

By Theorem~\ref{thm:FC-characterization},
the canonical reduced expression of a fully
commutative element consists of a sequence of
$A$-blocks followed by a sequence of $T$-blocks,
either of which may be empty.

If at least one $T$-block occurs, let $h$ be
the largest second index among the $T$-blocks.
Then every $A$-block has second index greater
than $h$.
If no $T$-block occurs, we set $h=0$.
This motivates the following definition.

\begin{definition}\label{def:A-part-count}
For $n\ge2$ and $0\le h\le n-1$, let $B_{n,h}$
denote the number of finite sequences of $A$-blocks
\begin{equation*}
    (A_{p_1,j_1},\ldots,A_{p_r,j_r})
\end{equation*}
satisfying
\begin{equation*}
    n>j_1>\cdots>j_r>h,
    \qquad
    p_1>\cdots>p_r\ge2,
    \qquad
    p_i\le j_i
    \quad (1\le i\le r).
\end{equation*}
Here the empty sequence is counted once.
\end{definition}

The following example illustrates the sequences counted
by $B_{n,h}$.

\begin{example}\label{ex:A-part-count}
Let $n=5$ and $h=2$.
Since
\begin{equation*}
    5>j_1>\cdots>j_r>2,
\end{equation*}
the only possible second indices are $3$ and $4$.
Thus each sequence contains at most two blocks.

The empty sequence contributes $1$.
The sequences with one block are
\begin{equation*}
    (A_{2,3}),\quad
    (A_{3,3}),\quad
    (A_{2,4}),\quad
    (A_{3,4}),\quad
    (A_{4,4}).
\end{equation*}
For a sequence with two blocks, the second indices
must be $(j_1,j_2)=(4,3)$.
The condition $p_1>p_2$ then gives precisely
\begin{equation*}
    (A_{3,4},A_{2,3}),\qquad
    (A_{4,4},A_{2,3}),\qquad
    (A_{4,4},A_{3,3}).
\end{equation*}
For example, $(A_{2,4},A_{3,3})$ is not counted,
since its initial indices are not strictly decreasing.
Therefore,
\begin{equation*}
    B_{5,2}=1+5+3=9.
\end{equation*}
\end{example}

To compute $B_{n,h}$, we interpret the parameters
of these $A$-blocks as the valley coordinates
of a Dyck path.

\begin{definition}\label{def:Dyck-path}
A \emph{Dyck path of semilength $N$} is a lattice
path from $(0,0)$ to $(N,N)$ consisting of north
steps $(0,1)$ and east steps $(1,0)$ that stays
weakly above the diagonal $y=x$.
A \emph{valley} is a vertex immediately preceded
by an east step and immediately followed by
a north step.
\end{definition}


The correspondence between $321$-avoiding permutations
and Dyck paths is classical; see, for example,
\cite{billeyJockuschStanley1993}. In particular, Chen, Mei, and Wang
\cite[Theorems~4 and~5]{ChenMeiWang2015}
give a bijection that relates the inversion number
to the heights of the valleys of a Dyck path.
We use the corresponding valley-coordinate encoding
in terms of our $A$-blocks, together with a restriction
on the initial north steps.

The following example illustrates Dyck paths and their valleys.

\begin{figure}[H]
    \centering
    %
    %
    \begin{minipage}[t]{0.48\textwidth}
        \centering
        \begin{tikzpicture}[
            scale=0.66,
            line cap=round,
            line join=round
        ]
            \draw[step=1,gray!30,thin]
                (0,0) grid (5,5);
            \draw[dashed,gray]
                (0,0) -- (5,5);

            \draw[very thick,blue]
                (0,0)
                -- (0,1)
                -- (0,2)
                -- (1,2)
                -- (1,3)
                -- (2,3)
                -- (2,4)
                -- (3,4)
                -- (4,4)
                -- (4,5)
                -- (5,5);

            \foreach \x/\y in {1/2,2/3,4/4} {
                \fill[blue]
                    (\x,\y) circle (2pt);
                \node[
                    below right,
                    font=\scriptsize,
                    text=blue
                ] at (\x,\y) {valley};
            }

            \fill (0,0) circle (1.5pt);
            \fill (5,5) circle (1.5pt);
            \node[below left,font=\scriptsize]
                at (0,0) {$(0,0)$};
            \node[above right,font=\scriptsize]
                at (5,5) {$(5,5)$};
        \end{tikzpicture}

        \par\smallskip
        {\small (a) A Dyck path}
    \end{minipage}
    \hfill
    %
    %
    \begin{minipage}[t]{0.48\textwidth}
        \centering
        \begin{tikzpicture}[
            scale=0.66,
            line cap=round,
            line join=round
        ]
            \draw[step=1,gray!30,thin]
                (0,0) grid (5,5);
            \draw[dashed,gray]
                (0,0) -- (5,5);

            \draw[very thick,red]
                (0,0)
                -- (0,1)
                -- (1,1)
                -- (2,1)
                -- (2,2)
                -- (2,3)
                -- (3,3)
                -- (3,4)
                -- (4,4)
                -- (5,4)
                -- (5,5);

            \fill[red]
                (2,1) circle (2pt);
            \node[
                below right,
                font=\scriptsize,
                text=red
            ] at (2,1) {$(2,1)$};

            \fill (0,0) circle (1.5pt);
            \fill (5,5) circle (1.5pt);
            \node[below left,font=\scriptsize]
                at (0,0) {$(0,0)$};
            \node[above right,font=\scriptsize]
                at (5,5) {$(5,5)$};
        \end{tikzpicture}

        \par\smallskip
        {\small (b) Not a Dyck path}
    \end{minipage}

    \caption{A Dyck path with all its valleys marked,
    and a lattice path that passes below the diagonal.}
    \label{fig:Dyck-path-example}
\end{figure}
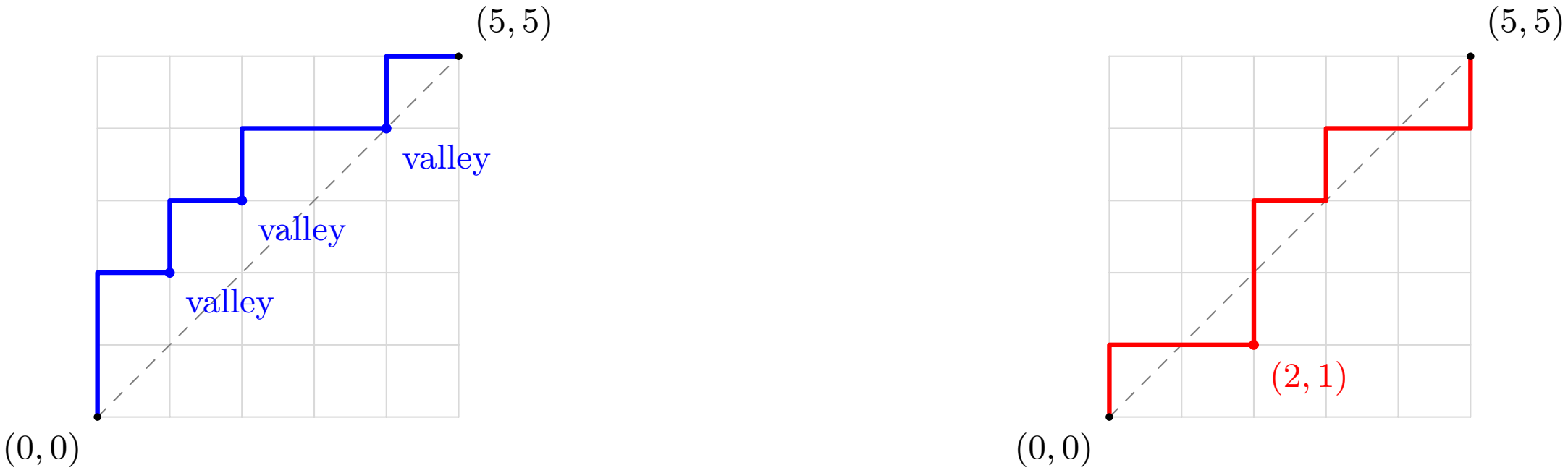

\begin{example}\label{ex:Dyck-path}
Figure~\ref{fig:Dyck-path-example} shows two lattice
paths from $(0,0)$ to $(5,5)$.

The path in Figure~\ref{fig:Dyck-path-example}(a)
is a Dyck path of semilength $5$, since it stays
weakly above the diagonal.
Its valleys are precisely the three marked points
$(1,2)$, $(2,3)$, and $(4,4)$.

The path in Figure~\ref{fig:Dyck-path-example}(b)
is not a Dyck path, since it passes below the
diagonal.
\end{example}

We now use the valley coordinates of Dyck paths
to describe the sequences of $A$-blocks counted
by $B_{n,h}$.

\begin{lem}\label{lem:A-part-Dyck-count}
Let $n\ge2$ and $0\le h\le n-1$.
The sequences of $A$-blocks counted by $B_{n,h}$
are in bijection with Dyck paths of semilength
$n-1$ whose first $h$ steps are north steps.
Consequently,
\begin{equation*}
    B_{n,h}
    =
    \binom{2n-h-2}{n-1}
    -
    \binom{2n-h-2}{n}
    =
    \frac{h+1}{n}
    \binom{2n-h-2}{n-1}.
\end{equation*}
In particular,
$B_{n,0}=\Cat_{n-1}$,
where
\begin{equation*}
    \Cat_N=\frac{1}{N+1}\binom{2N}{N}
\end{equation*}
is the $N$th Catalan number.
\end{lem}

\begin{proof}
Set $N=n-1$.
Given a nonempty sequence
\begin{equation*}
    (A_{p_1,j_1},\ldots,A_{p_r,j_r})
\end{equation*}
counted by $B_{n,h}$, read its blocks from right
to left and consider the sequence of points
\begin{equation*}
    (p_r-1,j_r-1),\ldots,(p_1-1,j_1-1).
\end{equation*}
The first coordinates are strictly increasing,
as are the second coordinates. Moreover,
for every $1\le i\le r$, we have
$1\le p_i-1\le j_i-1\le N-1$.

These points uniquely determine a Dyck path
whose valleys are precisely the specified points.
Indeed, the path starts with north steps,
reaches the first valley by east steps, and
then alternates north and east runs through
the remaining valleys.
After the last valley, it takes north steps
to height $N$ and then east steps to $(N,N)$.
The inequalities $ p_i-1\le j_i-1$ ensure that the path
stays weakly above the diagonal.

Conversely, the valley coordinates of any Dyck
path satisfy these inequalities, with both
coordinates strictly increasing from left to right.
Adding $1$ to each coordinate and reading the
valleys from right to left therefore recovers
a unique sequence of $A$-blocks satisfying the
required inequalities among the indices.
The empty sequence corresponds to the path
consisting of $N$ north steps followed by
$N$ east steps.

The condition $j_i>h$ says that every valley
has second coordinate at least $h$.
For a path with at least one valley, the second
coordinate of its first valley is the length
of its initial north run.
Thus this condition is equivalent to requiring
the first $h$ steps to be north steps.
The path with no valleys also satisfies this
requirement, since $h\le N$.
This proves the bijection.

It remains to count these paths.
After the first $h$ north steps, the remaining
path runs from $(0,h)$ to $(N,N)$ and stays
weakly above the diagonal $y=x$.
By the classical ballot number formula
\cite[Theorem~10.3.1]{KrattenthalerLatticePaths},
the number of such paths is
\begin{equation*}
    \binom{2N-h}{N}
    -
    \binom{2N-h}{N+1}.
\end{equation*}
Substituting $N=n-1$ and simplifying gives
\begin{equation*}
    B_{n,h}
    =
    \frac{h+1}{n}
    \binom{2n-h-2}{n-1}.
    \qedhere
\end{equation*}

\end{proof}

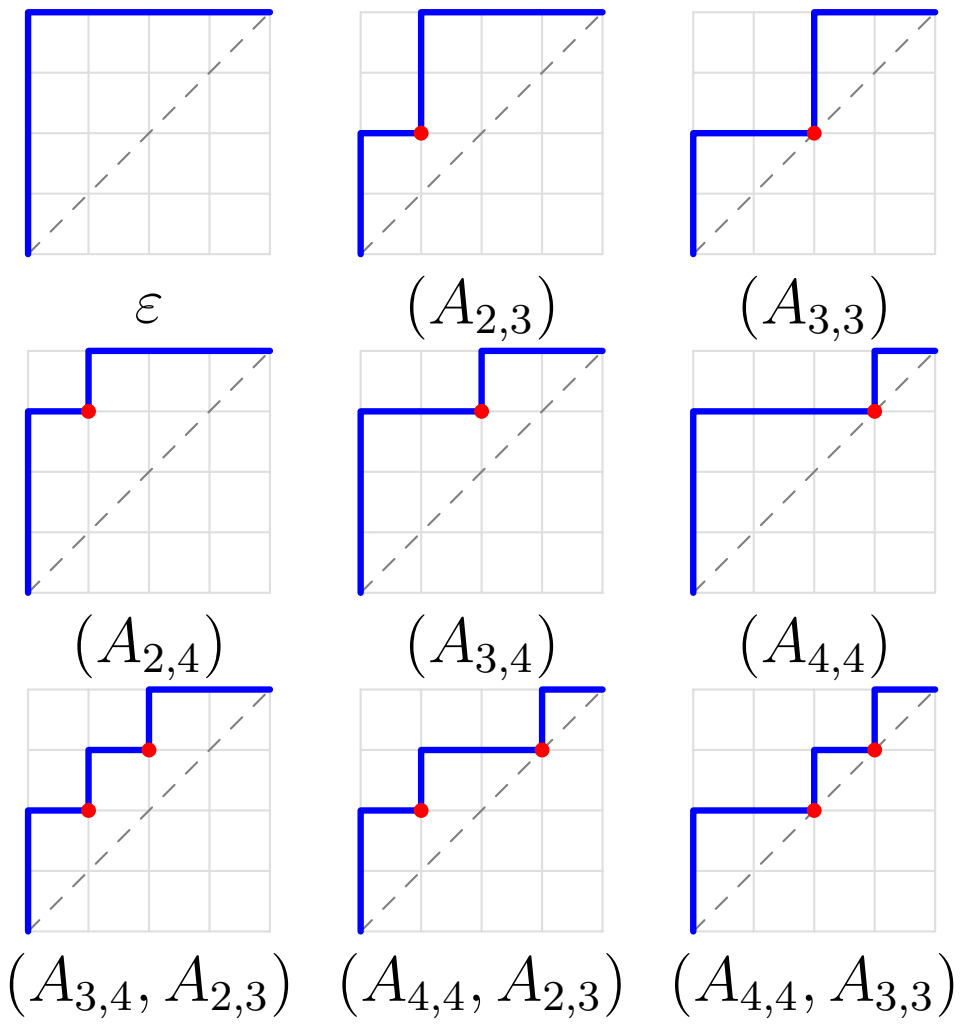
\begin{figure}[H]
    \centering
    \begin{tikzpicture}[
    scale=0.4,
    line cap=round,
    line join=round
]
    \tikzset{
        dyckgrid/.style={
            step=1,
            gray!25,
            thin
        },
        dyckpath/.style={
            very thick,
            blue
        }
    }


    \begin{scope}[shift={(0,0)}]
        \draw[dyckgrid] (0,0) grid (4,4);
        \draw[dashed,gray] (0,0)--(4,4);
        \draw[dyckpath]
            (0,0)--(0,4)--(4,4);
        \node at (2,-0.9) {$\varepsilon$};
    \end{scope}

    \begin{scope}[shift={(5.5,0)}]
        \draw[dyckgrid] (0,0) grid (4,4);
        \draw[dashed,gray] (0,0)--(4,4);
        \draw[dyckpath]
            (0,0)--(0,2)--(1,2)--(1,4)--(4,4);
        \fill[red] (1,2) circle (3.5pt);
        \node at (2,-0.9) {$(A_{2,3})$};
    \end{scope}

    \begin{scope}[shift={(11,0)}]
        \draw[dyckgrid] (0,0) grid (4,4);
        \draw[dashed,gray] (0,0)--(4,4);
        \draw[dyckpath]
            (0,0)--(0,2)--(2,2)--(2,4)--(4,4);
        \fill[red] (2,2) circle (3.5pt);
        \node at (2,-0.9) {$(A_{3,3})$};
    \end{scope}


    \begin{scope}[shift={(0,-5.6)}]
        \draw[dyckgrid] (0,0) grid (4,4);
        \draw[dashed,gray] (0,0)--(4,4);
        \draw[dyckpath]
            (0,0)--(0,3)--(1,3)--(1,4)--(4,4);
        \fill[red] (1,3) circle (3.5pt);
        \node at (2,-0.9) {$(A_{2,4})$};
    \end{scope}

    \begin{scope}[shift={(5.5,-5.6)}]
        \draw[dyckgrid] (0,0) grid (4,4);
        \draw[dashed,gray] (0,0)--(4,4);
        \draw[dyckpath]
            (0,0)--(0,3)--(2,3)--(2,4)--(4,4);
        \fill[red] (2,3) circle (3.5pt);
        \node at (2,-0.9) {$(A_{3,4})$};
    \end{scope}

    \begin{scope}[shift={(11,-5.6)}]
        \draw[dyckgrid] (0,0) grid (4,4);
        \draw[dashed,gray] (0,0)--(4,4);
        \draw[dyckpath]
            (0,0)--(0,3)--(3,3)--(3,4)--(4,4);
        \fill[red] (3,3) circle (3.5pt);
        \node at (2,-0.9) {$(A_{4,4})$};
    \end{scope}


    \begin{scope}[shift={(0,-11.2)}]
        \draw[dyckgrid] (0,0) grid (4,4);
        \draw[dashed,gray] (0,0)--(4,4);
        \draw[dyckpath]
            (0,0)--(0,2)--(1,2)--(1,3)--(2,3)--(2,4)--(4,4);
        \fill[red] (1,2) circle (3.5pt);
        \fill[red] (2,3) circle (3.5pt);
        \node at (2,-0.9) {$(A_{3,4},A_{2,3})$};
    \end{scope}

    \begin{scope}[shift={(5.5,-11.2)}]
        \draw[dyckgrid] (0,0) grid (4,4);
        \draw[dashed,gray] (0,0)--(4,4);
        \draw[dyckpath]
            (0,0)--(0,2)--(1,2)--(1,3)--(3,3)--(3,4)--(4,4);
        \fill[red] (1,2) circle (3.5pt);
        \fill[red] (3,3) circle (3.5pt);
        \node at (2,-0.9) {$(A_{4,4},A_{2,3})$};
    \end{scope}

    \begin{scope}[shift={(11,-11.2)}]
        \draw[dyckgrid] (0,0) grid (4,4);
        \draw[dashed,gray] (0,0)--(4,4);
        \draw[dyckpath]
            (0,0)--(0,2)--(2,2)--(2,3)--(3,3)--(3,4)--(4,4);
        \fill[red] (2,2) circle (3.5pt);
        \fill[red] (3,3) circle (3.5pt);
        \node at (2,-0.9) {$(A_{4,4},A_{3,3})$};
    \end{scope}
\end{tikzpicture}
    \caption{The Dyck paths corresponding to the $9$
    sequences counted by $B_{5,2}$.}
    \label{fig:A-part-Dyck-paths}
\end{figure}

Figure~\ref{fig:A-part-Dyck-paths} shows the $9$
Dyck paths corresponding to the sequences counted
by $B_{5,2}$ in Example~\ref{ex:A-part-count}.
The valleys are marked in red, and the corresponding $A$-blocks are shown below.

Having counted the possible $A$-blocks, we now count
the $T$-blocks with a prescribed largest second index.

\begin{lem}\label{lem:T-part-count}
Let $m\ge3$ and $1\le k\le h\le n-1$.
The number of sequences of $k$ $T$-blocks
\begin{equation*}
    (T_{a_1,h_1},\ldots,T_{a_k,h_k})
\end{equation*}
satisfying
\begin{equation*}
    h=h_1>h_2>\cdots>h_k\ge1,
    \quad
    a_i\in\mathbb Z/m\mathbb Z
    \quad (1\le i\le k),
    \quad
    a_i\ne a_{i+1}
    \quad (1\le i<k)
\end{equation*}
is
\begin{equation*}
    \binom{h-1}{k-1}m(m-1)^{k-1}.
\end{equation*}
Consequently, the total number of such sequences
with largest second index $h$, allowing any
positive number of blocks, is $m^h$.
\end{lem}

\begin{proof}
Since $h_1=h$, the remaining second indices
$h_2,\ldots,h_k$ are obtained by choosing
$k-1$ distinct elements from $\{1,\ldots,h-1\}$
and arranging them in decreasing order.
Thus there are
\begin{equation*}
    \binom{h-1}{k-1}
\end{equation*}
choices for the second indices.

For each such choice, the parameter $a_1$
has $m$ possible values.
Once $a_i$ has been chosen, the parameter
$a_{i+1}$ can be any element of
$\mathbb Z/m\mathbb Z$ other than $a_i$,
giving $m-1$ choices.
Hence the number of sequences with exactly
$k$ blocks is
\begin{equation*}
    \binom{h-1}{k-1}m(m-1)^{k-1}.
\end{equation*}

Summing over $k=1,\ldots,h$ and applying
the binomial theorem, we obtain
\begin{equation*}
        \sum_{k=1}^{h}
        \binom{h-1}{k-1}m(m-1)^{k-1}
        =
        m\bigl(1+(m-1)\bigr)^{h-1}
        =m^h.
\end{equation*}
\end{proof}

The preceding lemma counts only nonempty sequences
of $T$-blocks; the empty sequence is not included.

We now combine the counts for the $A$-blocks and
$T$-blocks to enumerate fully commutative elements
of $G(m,m,n)$.

\begin{thm}\label{thm:FC-enumeration}
Let $m\ge3$ and $n\ge2$.
The number of fully commutative elements in
$G(m,m,n)$ with respect to the Corran--Picantin
generating set is
\begin{equation*}
    N_{m,n}
    =
    \sum_{h=0}^{n-1}
    \frac{h+1}{n}
    \binom{2n-h-2}{n-1}m^h.
\end{equation*}
\end{thm}

\begin{proof}
By Theorem~\ref{thm:FC-characterization},
the canonical reduced expression of each fully
commutative element consists of a sequence of
$A$-blocks followed by a sequence of $T$-blocks.

Suppose first that there are no $T$-blocks.
The possible sequences of $A$-blocks are precisely
those counted by $B_{n,0}$.




Now suppose that at least one $T$-block occurs,
and let $h$ be the largest second index among
the $T$-blocks.
Then $1\le h\le n-1$, and every $A$-block
has second index greater than $h$.

For each fixed $h$, there are $B_{n,h}$ possible
sequences of $A$-blocks and, by
Lemma~\ref{lem:T-part-count}, $m^h$ possible
sequences of $T$-blocks.
These two sequences can be chosen independently.

Moreover, by the uniqueness of the canonical
block expression
(Proposition~\ref{prop:canonical-reduced-expression}),
distinct pairs of sequences give distinct elements.
Thus, for each fixed $h$, the number of fully
commutative elements whose largest second index
among the $T$-blocks is $h$ equals $B_{n,h}m^h$.

Since every nonempty sequence of $T$-blocks
has a unique largest second index, these cases
are disjoint.
Consequently,
\begin{equation*}
    N_{m,n}
    =
    B_{n,0}
    +
    \sum_{h=1}^{n-1}B_{n,h}m^h
    =
    \sum_{h=0}^{n-1}B_{n,h}m^h.
\end{equation*}
Substituting the formula for $B_{n,h}$ from
Lemma~\ref{lem:A-part-Dyck-count} gives
\begin{equation*}
    N_{m,n}
    =
    \sum_{h=0}^{n-1}
    \frac{h+1}{n}
    \binom{2n-h-2}{n-1}m^h.
\end{equation*}
\end{proof}

The following example evaluates the enumeration
formula for $n=5$.

\begin{example}\label{ex:FC-enumeration-n5}
Let $m\ge3$.
By Lemma~\ref{lem:A-part-Dyck-count}, we have
\begin{equation*}
    \begin{aligned}
        B_{5,0}
        &=\frac{1}{5}\binom{8}{4}=14, &
        B_{5,1}
        &=\frac{2}{5}\binom{7}{4}=14, &
        B_{5,2}
        &=\frac{3}{5}\binom{6}{4}=9, \\
        B_{5,3}
        &=\frac{4}{5}\binom{5}{4}=4, &
        B_{5,4}
        &=\frac{5}{5}\binom{4}{4}=1.
    \end{aligned}
\end{equation*}
Consequently, Theorem~\ref{thm:FC-enumeration} gives
\begin{equation*}
    \begin{aligned}
        N_{m,5}
        &=
        B_{5,0}
        +mB_{5,1}
        +m^2B_{5,2}
        +m^3B_{5,3}
        +m^4B_{5,4}\\
        &=
        m^4+4m^3+9m^2+14m+14.
    \end{aligned}
\end{equation*}
In particular, the number of fully commutative
elements of $G(3,3,5)$ is
\begin{equation*}
    N_{3,5}
    =
    81+108+81+42+14
    =
    326.
\end{equation*}
\end{example}

The enumeration formula in
Theorem~\ref{thm:FC-enumeration}
also yields a generating function in terms of
the generating function for Catalan numbers.

Recall the well-known generating function for
Catalan numbers (see~\cite{KrattenthalerLatticePaths}):
\begin{equation*}
    \Cat(z)
    =
    \sum_{r\ge0}\Cat_r z^r
    =
    \frac{1-\sqrt{1-4z}}{2z}.
\end{equation*}

We also use a classical coefficient formula for powers
of the Catalan generating function.
For integers $q\ge1$ and $r\ge0$, the coefficient
of $z^r$ in $\Cat(z)^q$ is
\cite[Equation~(2.3.2)]{GesselLagrangeInversion}
\begin{equation}\label{eq:Catalan-power-coefficient}
    \frac{q}{2r+q}\binom{2r+q}{r}
    =
    \frac{q}{r+q}\binom{2r+q-1}{r}.
\end{equation}

\begin{cor}\label{cor:FC-generating-function}
Let $m\ge3$. Then
\begin{equation*}
    1+\sum_{n\ge2}N_{m,n}z^{n-1}
    =
    \frac{\Cat(z)}{1-mz\Cat(z)}.
\end{equation*}
\end{cor}

\begin{proof}
Let $n\ge2$ and $0\le h\le n-1$.
Applying \eqref{eq:Catalan-power-coefficient}
with $q=h+1$, $r=n-h-1$ and Lemma~\ref{lem:A-part-Dyck-count}, we find that
the coefficient of $z^{n-h-1}$ in $\Cat(z)^{h+1}$ is
\begin{equation*}
    \frac{h+1}{n}
    \binom{2n-h-2}{n-h-1}
    =
    \frac{h+1}{n}
    \binom{2n-h-2}{n-1}
    =
    B_{n,h},
\end{equation*}
Consequently, the coefficient of $z^{n-1}$ in
$m^hz^h\Cat(z)^{h+1}$ is $m^hB_{n,h}$.

Now consider the formal power series
\begin{equation}\label{eq:FC-formal-power-series}
    \sum_{h\ge0}m^hz^h\Cat(z)^{h+1}.
\end{equation}
For each fixed $n\ge2$, the terms with $h\ge n$
do not contribute to the coefficient of $z^{n-1}$. For each $0\le h\le n-1$, the summand
$m^hz^h\Cat(z)^{h+1}$ contributes $m^hB_{n,h}$
to the coefficient of $z^{n-1}$ in \eqref{eq:FC-formal-power-series}. 
Thus, by Theorem~\ref{thm:FC-enumeration},
the coefficient of $z^{n-1}$ in this series is
\begin{equation*}
    \sum_{h=0}^{n-1}m^hB_{n,h}=N_{m,n}.
\end{equation*}
The constant term of
\eqref{eq:FC-formal-power-series} is $1$,
since $\Cat(0)=1$ and setting $z=0$ in \eqref{eq:FC-formal-power-series}
gives $1$. 
Therefore,
\begin{equation*}
    1+\sum_{n\ge2}N_{m,n}z^{n-1}
    =
    \sum_{h\ge0}m^hz^h\Cat(z)^{h+1}.
\end{equation*}

Finally, summing the formal geometric series gives
\begin{equation*}
        \sum_{h\ge0}m^hz^h\Cat(z)^{h+1}
        =
        \Cat(z)\sum_{h\ge0}\bigl(mz\Cat(z)\bigr)^h
        =
        \frac{\Cat(z)}{1-mz\Cat(z)},
\end{equation*}
which proves the desired identity.
\end{proof}

The generating function in
Corollary~\ref{cor:FC-generating-function}
allows us to compare our enumeration with that
of Feinberg, Kim, Lee, and Oh \cite{FKLO}. 
In \cite[Definition~3.8]{FKLO}, an element of
$G(m,m,n)$ is called fully commutative if its
image under a fixed embedding into $G(m,1,n)$
is fully commutative in the ambient group.
This definition is not the same as our definition using
the Corran--Picantin generating set.

These elements are enumerated in
\cite[Corollary~5.3]{FKLO}, and their generating
function is given in \cite[Remark~5.5]{FKLO} as
\begin{equation*}
    \frac{1-(m-1)z\Cat(z)}{1-mz\Cat(z)}.
\end{equation*}
On the other hand,
Corollary~\ref{cor:FC-generating-function} gives
\begin{equation*}
        1+z+\sum_{n\ge2}N_{m,n}z^n
        =
        1+z\big(
            1+\sum_{n\ge2}N_{m,n}z^{n-1}
        \big)
        =
        1+\frac{z\Cat(z)}{1-mz\Cat(z)}
        =
        \frac{1-(m-1)z\Cat(z)}{1-mz\Cat(z)}.
\end{equation*}
Thus, the fully commutative
elements of $G(m,m,n)$ with respect to the
Corran--Picantin generating set are equinumerous
with those counted in \cite{FKLO}.
However, this equality of cardinalities does not
imply that the two notions of full commutativity
are equivalent. 

We next refine our enumeration by the Corran--Picantin
length. The following lemma relates this length
to the usual Coxeter length in $S_n$.
For the corresponding canonical factorizations
in type $A$, see
\cite[Section~1.3]{stembridge1997some}.

\begin{lem}\label{lem:FC-length}
Let $m\ge3$ and $n\ge2$, and let
$g\in G(m,m,n)$ be fully commutative.
Write its canonical reduced expression as
\begin{equation*}
    L(g)=
    A_{p_1,j_1}\cdots A_{p_r,j_r}
    T_{a_1,h_1}\cdots T_{a_k,h_k}.
\end{equation*}
Then
\begin{equation*}
    \ell_{\mathrm{CP}}(g)
    =
    \sum_{i=1}^{r}(j_i-p_i+1)
    +
    \sum_{s=1}^{k}h_s
    =
    \ell(\phi(g)),
\end{equation*}
where $\ell$ denotes the usual Coxeter length in $S_n$.
\end{lem}

\begin{proof}
By definition, $A_{p,j}$ contains $j-p+1$
generators, while $T_{a,h}$ contains $h$ generators.
Since $L(g)$ is reduced, counting its letters gives
\begin{equation*}
    \ell_{\mathrm{CP}}(g)
    =
    \sum_{i=1}^{r}(j_i-p_i+1)
    +
    \sum_{s=1}^{k}h_s.
\end{equation*}

We now compute the length of $\phi(g)$.
Under the projection $\phi$, the blocks become
\begin{equation*}
    \phi(A_{p,j})=s_p\cdots s_j,
    \qquad
    \phi(T_{a,h})=s_1s_2\cdots s_h.
\end{equation*}
Apply these blocks from right to left.
A block $s_p\cdots s_j$ inserts the value $j+1$
in position $p$ among the values $1,\ldots,j+1$,
preserving the relative order of the smaller values.
Since $j+1$ is the largest of these values,
this insertion creates exactly $j+1-p$ inversions.
An omitted block leaves the corresponding value
at the end and creates no inversions.

Thus each $A$-block contributes $j_i-p_i+1$
inversions, and each $T$-block contributes $h_s$
inversions. The number of inversions in the row
permutation of $\phi(g)$ is therefore
\begin{equation*}
    \sum_{i=1}^{r}(j_i-p_i+1)
    +
    \sum_{s=1}^{k}h_s.
\end{equation*}
Since this inversion number equals the Coxeter
length of $\phi(g)$, the result follows.
\end{proof}

Although $\phi$ preserves the length of fully
commutative elements, it need not preserve
full commutativity, as the following example shows.

\begin{example}\label{ex:projection-not-FC}
Let $m\ge3$, and consider $g\in G(m,m,3)$ with
canonical reduced expression
\begin{equation*}
    L(g)=T_{0,2}T_{1,1}=t_0s_2t_1.
\end{equation*}
Since the two $T$-blocks have distinct parameters,
Theorem~\ref{thm:FC-characterization} implies
that $g$ is fully commutative.

Under the projection $\phi$, however, we have
\begin{equation*}
    \phi(g)=s_1s_2s_1=s_2s_1s_2.
\end{equation*}
By Lemma~\ref{lem:FC-length},
\begin{equation*}
    \ell(\phi(g))=\ell_{\mathrm{CP}}(g)=3,
\end{equation*}
so both displayed expressions for $\phi(g)$
are reduced. However, $\phi(g)$ is no longer fully commutative.
\end{example}

The length formula also determines the maximum length
of a fully commutative element and the number of
elements attaining this maximum.

\begin{cor}\label{cor:FC-maximal-length}
Let $m\ge3$ and $n\ge2$.
The maximum Corran--Picantin length of a fully
commutative element of $G(m,m,n)$ is
\begin{equation*}
    \binom{n}{2}.
\end{equation*}
This maximum is attained precisely by the elements
whose canonical reduced expressions have the form
\begin{equation*}
    L(g)=
    T_{a_1,n-1}T_{a_2,n-2}\cdots T_{a_{n-1},1}, \text{ with } a_i \neq a_{i+1}. 
\end{equation*}
\end{cor}

\begin{proof}
Let $g\in G(m,m,n)$ be fully commutative.
Since the second indices of the blocks in $L(g)$
are strictly decreasing, each index in
$\{1,\ldots,n-1\}$ occurs at most once.

By Lemma~\ref{lem:FC-length}, a $T$-block with
second index $j$ contributes $j$ to the length.
An $A$-block $A_{p,j}$ contributes
$j-p+1\le j-1$, since $p\ge2$.
An index that does not occur contributes nothing.
Therefore, 
\begin{equation*}
    \ell_{\mathrm{CP}}(g)
    \le
    \sum_{j=1}^{n-1}j
    =
    \binom{n}{2}.
\end{equation*}

Equality requires every second index
$j=1,\ldots,n-1$ to occur, with contribution
exactly $j$.
Thus every block must be a $T$-block, giving
the displayed form of $L(g)$.
The conditions on the parameters follow from
Theorem~\ref{thm:FC-characterization}.

Conversely, every expression of the displayed
form with the stated parameter conditions
represents a fully commutative element by
Theorem~\ref{thm:FC-characterization}.
Its length is $\binom{n}{2}$ by
Lemma~\ref{lem:FC-length}, so the bound is attained.
\end{proof}

The preceding characterization allows us to count
the fully commutative elements of maximum length.

\begin{cor}\label{cor:FC-maximal-length-count}
Let $m\ge3$ and $n\ge2$.
The number of fully commutative elements
$g\in G(m,m,n)$ with
$\ell_{\mathrm{CP}}(g)=\binom{n}{2}$ is
\begin{equation*}
    m(m-1)^{n-2}.
\end{equation*}
\end{cor}

\begin{proof}
By Corollary~\ref{cor:FC-maximal-length},
these elements have canonical reduced expressions
\begin{equation*}
    L(g)=
    T_{a_1,n-1}T_{a_2,n-2}\cdots T_{a_{n-1},1}, \text{ with } a_i\ne a_{i+1}.
\end{equation*}

There are $m$ choices for $a_1$.
For each $2\le i\le n-1$, there are $m-1$
choices for $a_i$, since $a_i$ must differ
from $a_{i-1}$.
Hence the number of such elements is
$m(m-1)^{n-2}$.
\end{proof}

We now refine the enumeration by recording the
Corran--Picantin length of each fully commutative
element.

\begin{definition}\label{def:FC-length-polynomial}
Let $m\ge3$ and $n\ge2$.
Define the length generating polynomial
\begin{equation*}
    F_{m,n}(q)
    =
    \sum_{\substack{g\in G(m,m,n)\\
                    g\text{ fully commutative}}}
    q^{\ell_{\mathrm{CP}}(g)}.
\end{equation*}

For $0\le h\le n-1$, let $B_{n,h}(q)$ be the
generating polynomial for the sequences of
$A$-blocks counted by $B_{n,h}$, where a sequence
\begin{equation*}
    (A_{p_1,j_1},\ldots,A_{p_r,j_r})
\end{equation*}
contributes
\begin{equation*}
    q^{\sum_{i=1}^{r}(j_i-p_i+1)}.
\end{equation*}
The empty sequence contributes $1$. 
\end{definition}

Setting $q=1$ recovers the unweighted counts in Theorem~\ref{thm:FC-enumeration}:
\begin{equation*}
    F_{m,n}(1)=N_{m,n},
    \qquad
    B_{n,h}(1)=B_{n,h}.
\end{equation*}

The characterization of FC lifts in
Section~\ref{sec:connections-types-A-D} provides
another interpretation of the length generating
polynomial $F_{m,n}(q)$ in terms of two
permutation statistics.

For $\pi\in S_n$, let $\operatorname{inv}(\pi)$
denote the number of inversions of $\pi$ and
let $\operatorname{lrmin}(\pi)$ denote the number
of left-to-right minima of $\pi$.
Recall that if $g$ is fully commutative and
$L(g)$ contains exactly $k$ $T$-blocks, then
Proposition~\ref{prop:canonical-block-record-structure}
gives
\begin{equation*}
    \operatorname{lrmin}(\phi(g))=k+1.
\end{equation*}

For $m\ge3$ and $t\ge1$, define
\begin{equation*}
    f_m(t)=
    \begin{cases}
        1, & t=1,\\
        m(m-1)^{t-2}, & t\ge2.
    \end{cases}
\end{equation*}
By Corollary~\ref{cor:FC-lift-count}, every
$\pi\in\operatorname{Av}_n(\mathcal P)$ with
$t$ left-to-right minima has exactly $f_m(t)$
FC lifts in $G(m,m,n)$.

\begin{cor}\label{cor:FC-length-permutation-statistics}
Let $m\ge3$ and $n\ge2$.
Then
\begin{equation*}
    F_{m,n}(q)
    =
    \sum_{\pi\in\operatorname{Av}_n(\mathcal P)}
    f_m\bigl(\operatorname{lrmin}(\pi)\bigr)
    q^{\operatorname{inv}(\pi)},
\end{equation*}
where $\mathcal P=\{1432,2431,4132,4231\}$.
\end{cor}

\begin{proof}
By Theorem~\ref{thm:FC-lift-patterns}, the
permutations admitting FC lifts in $G(m,m,n)$
are precisely those in
$\operatorname{Av}_n(\mathcal P)$.

Fix $\pi\in\operatorname{Av}_n(\mathcal P)$.
For every FC lift $g$ of $\pi$,
Lemma~\ref{lem:FC-length} gives
\begin{equation*}
    \ell_{\mathrm{CP}}(g)
    =
    \ell(\pi)
    =
    \operatorname{inv}(\pi).
\end{equation*}
Thus all FC lifts of $\pi$ have the same
Corran--Picantin length.
Since there are exactly
$f_m\bigl(\operatorname{lrmin}(\pi)\bigr)$
such lifts, their total contribution to
$F_{m,n}(q)$ is
\begin{equation*}
    f_m\bigl(\operatorname{lrmin}(\pi)\bigr)
    q^{\operatorname{inv}(\pi)}.
\end{equation*}
Summing over all
$\pi\in\operatorname{Av}_n(\mathcal P)$
proves the result.
\end{proof}

The following example illustrates how the FC lifts
of a single permutation contribute to the length
generating polynomial.

\begin{example}\label{ex:FC-length-permutation-statistics}
Let $m\ge3$, and consider the permutation
$\pi=34521$ from Example~\ref{ex:FC-lift-count}.
Its left-to-right minima are $3,2,1$, and we have
\begin{equation*}
    \operatorname{lrmin}(\pi)=3,
    \qquad
    \operatorname{inv}(\pi)=7.
\end{equation*}
By Corollary~\ref{cor:FC-length-permutation-statistics},
the total contribution of the FC lifts of $\pi$
to $F_{m,5}(q)$ is
\begin{equation*}
    f_m(3)q^7=m(m-1)q^7.
\end{equation*}

In particular, when $m=3$, the permutation $\pi$
has six FC lifts in $G(3,3,5)$, each of
Corran--Picantin length $7$.

For instance, the element $g$ in
Example~\ref{ex:FC-matrix-criterion}
is one of these six lifts.
Recall that its canonical reduced expression is
\begin{equation*}
    L(g)
    =
    A_{3,4}A_{2,3}T_{1,2}T_{2,1}
    =
    (s_3s_4)(s_2s_3)(t_1s_2)t_2.
\end{equation*}
Indeed,
\begin{equation*}
    \ell_{\mathrm{CP}}(g)=2+2+2+1=7.
\end{equation*}
\end{example}

We next compute $F_{m,n}(q)$ directly from
the canonical reduced expressions in
Theorem~\ref{thm:FC-characterization}.
Having defined $B_{n,h}(q)$ for sequences of
$A$-blocks, we now introduce the corresponding
generating polynomial for nonempty sequences
of $T$-blocks with a prescribed largest
second index.




\begin{definition}\label{def:T-block-length-polynomial}
Let $m\ge3$ and $1\le h\le n-1$.
For each $1\le k\le h$, consider all sequences
of $T$-blocks
\begin{equation*}
    (T_{a_1,h_1},\ldots,T_{a_k,h_k})
\end{equation*}
satisfying
\begin{equation*}
    h=h_1>h_2>\cdots>h_k\ge1,
\end{equation*}
where $a_i\in\mathbb Z/m\mathbb Z$ for
$1\le i\le k$ and $a_i\ne a_{i+1}$ for
$1\le i<k$.

Let $P_{m,h}(q)$ be the generating polynomial
for all such sequences, where the coefficient
of $q^d$ counts the sequences whose total
number of generators is $d$.
Equivalently, each sequence contributes
$q^{h_1+\cdots+h_k}$.
\end{definition}

The following example illustrates how $P_{m,h}(q)$
records the total number of generators in a sequence
of $T$-blocks.

\begin{example}\label{ex:T-block-length-polynomial}
Let $m=3$, $h=3$, and $n\ge4$.
The largest second index is fixed at $3$, while
the remaining second indices can be chosen from
$\{1,2\}$ and must occur in decreasing order.
Thus there are four possible forms of sequences.

In the following table, all parameters belong to
$\mathbb Z/3\mathbb Z$, and the length is the total
number of generators in the sequence.
\begin{equation*}
    \begin{array}{c|c|c|c}
        \text{Sequence}
        & \text{Restrictions}
        & \text{Length}
        & \text{Number}\\
        \hline
        (T_{a,3})
        & \text{none}
        & 3
        & 3\\
        (T_{a,3},T_{b,1})
        & a\ne b
        & 4
        & 3\cdot2=6\\
        (T_{a,3},T_{b,2})
        & a\ne b
        & 5
        & 3\cdot2=6\\
        (T_{a,3},T_{b,2},T_{c,1})
        & a\ne b,\ b\ne c
        & 6
        & 3\cdot2\cdot2=12
    \end{array}
\end{equation*}
For instance, in the last row, there are three
choices for $a$, two choices for $b$ different
from $a$, and two choices for $c$ different
from $b$. The parameters $a$ and $c$ are
allowed to be equal.

It follows that
\begin{equation*}
    P_{3,3}(q)
    =
    3q^3+6q^4+6q^5+12q^6.
\end{equation*}
Setting $q=1$ gives
\begin{equation*}
    P_{3,3}(1)=3+6+6+12=27=3^3,
\end{equation*}
in agreement with Lemma~\ref{lem:T-part-count}.
\end{example}

We first compute the contribution of nonempty
sequences of $T$-blocks with a prescribed
largest second index.

The following lemma gives an explicit formula
for $P_{m,h}(q)$.

\begin{lem}\label{lem:T-block-length-enumeration}
Let $m\ge3$ and $1\le h\le n-1$.
Then
\begin{equation*}
    P_{m,h}(q)
    =
    mq^h
    \prod_{j=1}^{h-1}\bigl(1+(m-1)q^j\bigr).
\end{equation*}
\end{lem}

\begin{proof}
Since the largest second index is $h$, the first
$T$-block must be $T_{a_1,h}$.
There are $m$ choices for $a_1$, and this block
contributes $q^h$ to the generating polynomial.

We now consider the remaining second indices
$j=h-1,h-2,\ldots,1$.
For each $j$, there are two possibilities.
If no $T$-block with second index $j$ is chosen,
the contribution is $1$.
Otherwise, we choose a block $T_{a,j}$, where
$a$ must differ from the parameter of the
most recently chosen $T$-block.
There are $m-1$ choices for $a$, and the block
contributes $q^j$.
Thus the total contribution at each index $j$ is
\begin{equation*}
    1+(m-1)q^j.
\end{equation*}

Since the number of choices at each index is
independent of the preceding choices, we obtain
\begin{equation*}
    P_{m,h}(q)
    =
    mq^h
    \prod_{j=1}^{h-1}\bigl(1+(m-1)q^j\bigr).
\end{equation*}
\end{proof}

We now combine the generating polynomials for
sequences of $A$-blocks and $T$-blocks to obtain
the length generating polynomial for fully
commutative elements of $G(m,m,n)$.

\begin{thm}\label{thm:FC-length-enumeration}
Let $m\ge3$ and $n\ge2$. Then
\begin{equation}\label{eq:FC-length-enumeration}
    F_{m,n}(q)
    =
    B_{n,0}(q)
    +
    \sum_{h=1}^{n-1}
    B_{n,h}(q)P_{m,h}(q).
\end{equation}
Equivalently,
\begin{equation*}
    F_{m,n}(q)
    =
    B_{n,0}(q)
    +
    m\sum_{h=1}^{n-1}
    B_{n,h}(q)q^h
    \prod_{j=1}^{h-1}
    \bigl(1+(m-1)q^j\bigr).
\end{equation*}
\end{thm}

\begin{proof}
By Theorem~\ref{thm:FC-characterization},
the canonical reduced expression of each fully
commutative element consists of a sequence of
$A$-blocks followed by a sequence of $T$-blocks.

If there are no $T$-blocks, the length generating
polynomial is $B_{n,0}(q)$.

Now suppose that at least one $T$-block occurs,
and let $h$ be the largest second index among
the $T$-blocks.
Then every $A$-block has second index greater
than $h$.

By definition, $B_{n,h}(q)$ is the generating
polynomial for the possible sequences of
$A$-blocks, while $P_{m,h}(q)$ is the generating
polynomial for the possible sequences of
$T$-blocks.

These sequences can be chosen independently.
Moreover, by Lemma~\ref{lem:FC-length},
the length of their concatenation is the sum
of the lengths of the two sequences.
Thus their combined generating polynomial is
\begin{equation*}
    B_{n,h}(q)P_{m,h}(q).
\end{equation*}
By the uniqueness of canonical reduced expressions,
we can sum over $h=1,\ldots,n-1$ and include
the case with no $T$-blocks. Therefore, 
\begin{equation*}
    F_{m,n}(q)
    =
    B_{n,0}(q)
    +
    \sum_{h=1}^{n-1}
    B_{n,h}(q)P_{m,h}(q).
\end{equation*}
The second formula follows from
Lemma~\ref{lem:T-block-length-enumeration}.
\end{proof}

To make \eqref{eq:FC-length-enumeration} explicit, we now derive
a recurrence for $B_{n,h}(q)$.
The following recurrence is the $A$-block counterpart
of the refined inversion recurrence in
\cite[Lemma~1]{ChenMeiWang2015}.
We give a direct proof using the block parameters.

\begin{lem}\label{lem:A-block-length-recurrence}
For $n\ge2$, we have
\begin{equation*}
    B_{n,n-1}(q)=1,
    \qquad
    B_{n,0}(q)=B_{n,1}(q).
\end{equation*}
For $n\ge3$ and $1\le h\le n-2$, we have
\begin{equation}\label{eq:A-block-length-recurrence}
    B_{n,h}(q)
    =
    B_{n,h+1}(q)
    +
    \sum_{d=1}^{h}
    q^d B_{n-h+d-1,d}(q).
\end{equation}
\end{lem}

\begin{proof}
When $h=n-1$, no nonempty sequence of $A$-blocks
is permitted, since every second index is at most
$n-1$.
The empty sequence contributes $1$, so
$B_{n,n-1}(q)=1$.

Moreover, every $A$-block has second index at least
$2$. Thus requiring the second indices to be greater
than $0$ or greater than $1$ gives the same collection
of sequences, proving $B_{n,0}(q)=B_{n,1}(q)$.

Now let $n\ge3$ and $1\le h\le n-2$.
We partition the sequences contributing to
$B_{n,h}(q)$ according to whether a block with
second index $h+1$ occurs.

If no such block occurs, all second indices
are greater than $h+1$.
These sequences are precisely those contributing
to $B_{n,h+1}(q)$.

Otherwise, since the second indices are strictly
decreasing, the block with second index $h+1$
is the last block.
Write it as $A_{p,h+1}$, where $2\le p\le h+1$,
and set
\begin{equation*}
    d=h-p+2.
\end{equation*}
Thus $1\le d\le h$, and the last block contains
exactly $d$ generators.

Fix $p$ in this range.
Delete the last block and replace every remaining
block $A_{u,v}$ by
\begin{equation*}
    A_{u-p+1,v-p+1}.
\end{equation*}
Before this replacement, the remaining parameters
satisfy
\begin{equation*}
    p<u\le v\le n-1,
    \qquad
    v>h+1.
\end{equation*}
Consequently, the new parameters satisfy
\begin{equation*}
    2\le u-p+1\le v-p+1\le n-p,
    \qquad
    v-p+1>d.
\end{equation*}
Both sequences of indices remain strictly decreasing.
Hence the resulting sequence is one of those
contributing to $B_{n-p+1,d}(q)$.

Conversely, starting with any sequence contributing
to $B_{n-p+1,d}(q)$, add $p-1$ to both indices
of every block and append $A_{p,h+1}$.
This recovers a unique sequence of the original
form.
The construction also applies when deleting
the last block leaves the empty sequence.

The replacement preserves the number of generators
in every remaining block, since
\begin{equation*}
    (v-p+1)-(u-p+1)+1=v-u+1.
\end{equation*}
The deleted block contributes $d$ generators.
Therefore, the sequences ending in $A_{p,h+1}$
contribute
\begin{equation*}
    q^d B_{n-p+1,d}(q)
    =
    q^d B_{n-h+d-1,d}(q).
\end{equation*}

As $p$ varies from $2$ to $h+1$, the parameter
$d=h-p+2$ takes each value in $\{1,\ldots,h\}$
exactly once.
Summing these contributions and including the
sequences with no block of second index $h+1$
proves \eqref{eq:A-block-length-recurrence}.
\end{proof}

The preceding recurrence can also be written
using only adjacent values of the parameters.

\begin{cor}\label{cor:A-block-short-recurrence}
Let $n\ge3$ and $1\le h\le n-2$.
Then
\begin{equation*}
    B_{n,h}(q)
    =
    B_{n,h+1}(q)
    +
    B_{n-1,h-1}(q)
    +
    (q^h-1)B_{n-1,h}(q).
\end{equation*}
\end{cor}

\begin{proof}
For $h\ge2$, applying
\eqref{eq:A-block-length-recurrence}
with parameters $n-1$ and $h-1$ gives
\begin{equation*}
    \sum_{d=1}^{h-1}
    q^d B_{n-h+d-1,d}(q)
    =
    B_{n-1,h-1}(q)-B_{n-1,h}(q).
\end{equation*}
This identity also holds for $h=1$:
the sum is empty, and the right-hand side
is 
\begin{equation*}
    B_{n-1,0}(q)-B_{n-1,1}(q)=0.
\end{equation*}

Separating the term with $d=h$ in
\eqref{eq:A-block-length-recurrence}, we obtain
\begin{equation*}
    \begin{aligned}
        B_{n,h}(q)
        &=
        B_{n,h+1}(q)
        +
        \sum_{d=1}^{h-1}
        q^d B_{n-h+d-1,d}(q)
        +
        q^hB_{n-1,h}(q)\\
        &=
        B_{n,h+1}(q)
        +
        B_{n-1,h-1}(q)
        +
        (q^h-1)B_{n-1,h}(q).
    \end{aligned}
\end{equation*}
\end{proof}

\begin{example}\label{ex:A-block-length-recurrence}
We compute $B_{5,2}(q)$ using
Corollary~\ref{cor:A-block-short-recurrence}.
For $n\ge3$, the only nonempty sequences counted by
$B_{n,n-2}$ consist of a single block $A_{p,n-1}$
with $2\le p\le n-1$.
As $p$ runs from $2$ to $n-1$, the length $n-p$ takes
each value from $1$ to $n-2$ exactly once.
Including the empty sequence gives
\begin{equation*}
    B_{n,n-2}(q)=\sum_{d=0}^{n-2}q^d.
\end{equation*}
In particular,
\begin{equation*}
    B_{3,1}(q)=1+q,\qquad
    B_{4,2}(q)=1+q+q^2,\qquad
    B_{5,3}(q)=1+q+q^2+q^3.
\end{equation*}

For $h=1$, the identity $B_{n-1,0}(q)=B_{n-1,1}(q)$
reduces the recurrence to
\begin{equation*}
    B_{n,1}(q)=B_{n,2}(q)+qB_{n-1,1}(q).
\end{equation*}
Thus $B_{4,1}(q)=(1+q+q^2)+q(1+q)=1+2q+2q^2$.
Applying the recurrence with $n=5$ and $h=2$, we obtain
\begin{equation*}
    \begin{aligned}
        B_{5,2}(q)
        &=B_{5,3}(q)+B_{4,1}(q)+(q^2-1)B_{4,2}(q)\\
        &=(1+q+q^2+q^3)+(1+2q+2q^2)
          +(q^2-1)(1+q+q^2)\\
        &=1+2q+3q^2+2q^3+q^4.
    \end{aligned}
\end{equation*}
Grouping the nine sequences in
Example~\ref{ex:A-part-count} by length
gives the same coefficients.
\begin{equation*}
    \begin{array}{c|l}
        \text{Length} & \text{Sequences of }A\text{-blocks}\\
        \hline
        0 & \text{empty sequence}\\
        1 & (A_{3,3}),\ (A_{4,4})\\
        2 & (A_{2,3}),\ (A_{3,4}),\ (A_{4,4},A_{3,3})\\
        3 & (A_{2,4}),\ (A_{4,4},A_{2,3})\\
        4 & (A_{3,4},A_{2,3})
    \end{array}
\end{equation*}
In particular, $B_{5,2}(1)=9=B_{5,2}$.
\end{example}

We now refine the count in Example~\ref{ex:FC-enumeration-n5}
by Corran--Picantin length.

\begin{example}\label{ex:FC-length-enumeration}
Let $m\ge3$.
As in Example~\ref{ex:A-block-length-recurrence},
the recurrence for $h=1$ gives
\begin{equation*}
        B_{5,0}(q)=B_{5,1}(q)
        =B_{5,2}(q)+qB_{4,1}(q)
        =1+3q+5q^2+4q^3+q^4.
\end{equation*}
Since $B_{5,4}(q)=1$ and $P_{m,1}(q)=mq$,
Theorem~\ref{thm:FC-length-enumeration} gives
\begin{equation*}
    F_{m,5}(q)
    =(1+mq)B_{5,1}(q)
    +B_{5,2}(q)P_{m,2}(q)
    +B_{5,3}(q)P_{m,3}(q)+P_{m,4}(q).
\end{equation*}
Consider, for instance, the coefficient of $q^3$.
Since $B_{5,2}(q)$ begins with $1+2q$ and
$P_{m,2}(q)=mq^2+m(m-1)q^3$, the second summand
contributes $2m+m(m-1)$.
Adding the contributions of the four summands in order gives
\begin{equation*}
    (4+5m)+\bigl(2m+m(m-1)\bigr)+m+0=m^2+7m+4.
\end{equation*}

Substituting the products from
Lemma~\ref{lem:T-block-length-enumeration} and expanding, we obtain
\begin{equation*}
    \begin{aligned}
        F_{m,5}(q)
        ={}&1+(m+3)q+(4m+5)q^2+(m^2+7m+4)q^3\\
        &{}+(3m^2+6m+1)q^4+2m(3m-1)q^5\\
        &{}+m(m^2+3m-2)q^6+2m(m-1)(m+1)q^7\\
        &{}+m(m-1)(2m-1)q^8+2m(m-1)^2q^9
        +m(m-1)^3q^{10}.
    \end{aligned}
\end{equation*}
Setting $q=1$ recovers the unweighted count
\begin{equation*}
    F_{m,5}(1)=m^4+4m^3+9m^2+14m+14=N_{m,5}.
\end{equation*}
As predicted by Corollaries~\ref{cor:FC-maximal-length}
and~\ref{cor:FC-maximal-length-count}, the polynomial has
degree $10=\binom{5}{2}$ and leading coefficient $m(m-1)^3$.
\end{example}


\section{Future questions}\label{sec:open}

The results in Sections~2--4 characterize and enumerate fully
commutative elements of $G(m,m,n)$ with respect to
the Corran--Picantin generating set. We conclude
with questions concerning other generating sets,
the structure of reduced expressions, and the
statistics arising from our canonical blocks.

\medskip
\noindent\textbf{1. The classical generating set.}
Consider the classical generating set
\begin{equation*}
    \mathcal S_{\mathrm{cl}}
    =\{t_0,t_1,s_2,\ldots,s_{n-1}\}.
\end{equation*}
Here reduced expressions and full commutativity
are defined using the minimum number of generators
from $\mathcal S_{\mathrm{cl}}$.
For $m=2$ and $n\ge4$, this gives the usual Coxeter
generating set of type $D_n$.
Wang~\cite[Section~4.1]{wang2023note} studies full
commutativity for this generating set, including
enumeration in small ranks. Her examples also show
that a fully commutative element can contain a
submatrix that belongs to a smaller group
$G(m,m,r)$ and is not fully commutative there.
Thus the ordinary submatrix-avoidance approach
does not extend directly to this setting.

Can one give a combinatorial characterization
and an enumeration of these elements for general
$m\ge3$ and $n\ge3$? In particular, can full
commutativity with respect to $\mathcal S_{\mathrm{cl}}$
be described in terms of CP canonical block
parameters? It would also be useful to characterize
the elements that are fully commutative with
respect to both generating sets.

\medskip

\noindent\textbf{2. Connections with permutation patterns.}
Theorem~\ref{thm:FC-lift-patterns} shows that
the permutations admitting FC lifts are precisely
those in
$\operatorname{Av}_n(\mathcal P)$.
This avoidance class has also appeared in the
study of single-peaked preferences in social
choice theory~\cite{LacknerLackner2017}.
Moreover, Bruner~\cite{Bruner2015} gave a
bijective enumeration of this class in terms
of lattice paths.

Can these different combinatorial interpretations
be used to obtain further information about
FC lifts?
In view of
Corollary~\ref{cor:FC-length-permutation-statistics},
what other natural permutation statistics on
$\operatorname{Av}_n(\mathcal P)$ can be read
directly from the canonical block parameters
of an FC lift?

\medskip
\noindent\textbf{3. Comparison with collections and packets.}
Feinberg, Kim, Lee, and Oh~\cite{FKLO} organize
their fully commutative elements into collections
and packets using canonical words. For $m\ge3$,
our enumeration for $G(m,m,n)$ agrees with theirs,
although the generating sets and length functions
used in the two approaches are different.
This suggests comparing the parameters underlying
the two descriptions.

Can the CP canonical block parameters be related
explicitly to the collection and packet data in
\cite{FKLO}? In particular, how can CP length and
the number of $T$-blocks be read from their
canonical words, and how are these statistics
distributed within each packet? Such a comparison
would clarify how the two decompositions account
for the same enumeration.

\medskip
\noindent\textbf{4. The asymptotic distribution of length.}
Theorem~\ref{thm:FC-length-enumeration} determines
the length generating polynomial $F_{m,n}(q)$.
Fix $m\ge3$, choose $g_n$ uniformly from the
CP fully commutative elements of $G(m,m,n)$,
and set
\begin{equation*}
    X_n=\ell_{\mathrm{CP}}(g_n).
\end{equation*}
Then
\begin{equation*}
    \mathbb E\bigl[q^{X_n}\bigr]
    =\frac{F_{m,n}(q)}{N_{m,n}}.
\end{equation*}
What are the asymptotic mean and variance of
$X_n$ as $n\to\infty$? Does a suitable
normalization of $X_n$ converge in distribution,
and, if so, what is the limiting distribution?

By Lemma~\ref{lem:FC-length}, $X_n$ is also the
number of inversions of $\phi(g_n)$.
The distribution induced on the underlying
permutations is weighted by their numbers of FC
lifts, which depend on their numbers of
left-to-right minima. It is therefore natural
to study the joint asymptotic behavior of CP
length and the number of these minima.

\bibliography{my}

@article{corran2011new,
  title={A new {G}arside structure for the braid groups of type $(e, e, r)$},
  author={Corran, Ruth and Picantin, Matthieu},
  journal={Journal of the London Mathematical Society},
  volume={84},
  number={3},
  pages={689--711},
  year={2011},
  publisher={Oxford University Press}
}

@Article{GesselLagrangeInversion,
  author  = {Ira M. Gessel},
  title   = {{Lagrange} inversion},
  journal = {J. Combin. Theory Ser. A},
  volume  = {144},
  year    = {2016},
  pages   = {212--249},
  doi     = {10.1016/j.jcta.2016.06.018}
}

@InCollection{KrattenthalerLatticePaths,
  author    = {Christian Krattenthaler},
  title     = {Lattice Path Enumeration},
  booktitle = {Handbook of Enumerative Combinatorics},
  editor    = {Mikl{\'o}s B{\'o}na},
  publisher = {CRC Press},
  year      = {2015},
  pages     = {589--678},
  doi       = {10.1201/b18255-13}
}

@Article{Neaime,
  author  = {Georges Neaime},
  title   = {Interval {Garside} structures for the complex braid groups {$B(e,e,n)$}},
  journal = {Trans. Amer. Math. Soc.},
  volume  = {372},
  number  = {12},
  year    = {2019},
  pages   = {8815--8848},
  doi     = {10.1090/tran/7885}
}

@article{stembridge1996fully,
  title={On the fully commutative elements of {C}oxeter groups},
  author={Stembridge, John R.},
  journal={Journal of Algebraic Combinatorics},
  volume={5},
  number={4},
  pages={353--385},
  year={1996},
  publisher={Springer}
}

@article{stembridge1997some,
  title={Some combinatorial aspects of reduced words in finite {C}oxeter groups},
  author = {Stembridge, John R.},
  journal={Transactions of the American Mathematical Society},
  volume={349},
  number={4},
  pages={1285--1332},
  year={1997}
}

@article{stembridge1998enumeration,
  title={The enumeration of fully commutative elements of {C}oxeter groups},
  author={Stembridge, John R.},
  journal={Journal of Algebraic Combinatorics},
  volume={7},
  pages={291--320},
  year={1998},
  publisher={Springer}
}

@article{wang2023note,
  title={A note on fully commutative elements in complex reflection groups},
  author={Wang, Jiayuan},
  journal={Discrete Mathematics},
  volume={346},
  number={12},
  pages={113611},
  year={2023},
  publisher={Elsevier}
}

@article{FKLO,
    author  = {Feinberg, Gabriel and
               Kim, Sungsoon and
               Lee, Kyu-Hwan and
               Oh, Se-jin},
    title   = {Fully commutative elements of the
               complex reflection groups},
    journal = {Journal of Algebra},
    volume  = {558},
    pages   = {371--394},
    year    = {2020}
}

@PhdThesis{fan1995hecke,
  author = {C. Kenneth Fan},
  title  = {A {Hecke} algebra quotient and properties of
            commutative elements of a {Weyl} group},
  school = {Massachusetts Institute of Technology},
  year   = {1995}
}

@Article{billeyJockuschStanley1993,
  author  = {Sara C. Billey and William Jockusch
             and Richard P. Stanley},
  title   = {Some combinatorial properties of
             {Schubert} polynomials},
  journal = {J. Algebraic Combin.},
  volume  = {2},
  number  = {4},
  pages   = {345--374},
  year    = {1993},
  doi     = {10.1023/A:1022419800503}
}

@Article{ChenMeiWang2015,
  author  = {Pingge Chen and Zhousheng Mei and Suijie Wang},
  title   = {Inversion formulae on permutations avoiding {321}},
  journal = {Electron. J. Combin.},
  volume  = {22},
  number  = {4},
  year    = {2015},
  pages   = {Paper P4.28, 9 pp.},
  doi     = {10.37236/5451}
}

@misc{Bruner2015,
  author        = {Marie-Louise Bruner},
  title         = {Central binomial coefficients also count
                   (2431,4231,1432,4132)-avoiders},
  year          = {2015},
  note   = {arXiv:1505.04929},
  eprint        = {1505.04929},
  archivePrefix = {arXiv},
  primaryClass  = {math.CO},
  doi           = {10.48550/arXiv.1505.04929}
}

@article{LacknerLackner2017,
  author  = {Lackner, Marie-Louise and Lackner, Martin},
  title   = {On the likelihood of single-peaked preferences},
  journal = {Social Choice and Welfare},
  volume  = {48},
  pages   = {717--745},
  year    = {2017},
  doi     = {10.1007/s00355-017-1033-0}
}
\end{document}